\documentclass[12pt,reqno]{amsart}

\usepackage{amsmath,amssymb,amsthm,mathtools}
\usepackage{microtype,needspace}
\usepackage[numbers,sort&compress]{natbib}

\usepackage[colorlinks=true,linkcolor=blue,citecolor=blue,urlcolor=black,
            bookmarksnumbered=true,hypertexnames=false]{hyperref}
\hypersetup{
  pdftitle={Multiplicity and bifurcation in the even Lp Minkowski problem},
  pdfauthor={Zhenzhou Feng, Wenchuan Hu, Junjie Shan},
  pdfsubject={Convex geometry},
  pdfkeywords={Even Lp Minkowski problem, negative p, multiplicity,
               bifurcation, topological degree}}
\ifdefined\pdfglyphtounicode
  \InputIfFileExists{glyphtounicode-cmr.tex}{}{}
  \pdfglyphtounicode{vextendsingle}{007C}
  \pdfglyphtounicode{mu}{03BC}
  \pdfglyphtounicode{Omega}{03A9}
  \pdfglyphtounicode{Delta}{0394}
\fi

\allowdisplaybreaks[1]
\numberwithin{equation}{section}
\newtheorem{theorem}{Theorem}[section]
\newtheorem{lemma}[theorem]{Lemma}
\newtheorem{proposition}[theorem]{Proposition}

\newcommand{\keepstatement}{%
  \interlinepenalty=10000\relax
  \predisplaypenalty=10000\relax
  \postdisplaypenalty=10000\relax}
\AddToHook{env/theorem/begin}{\keepstatement}
\AddToHook{env/lemma/begin}{\keepstatement}
\AddToHook{env/proposition/begin}{\keepstatement}

\newcommand{\R}{\mathbb R}
\newcommand{\Id}{\mathrm{Id}}
\newcommand{\JJ}{\mathcal J}
\DeclareMathOperator{\diag}{diag}
\DeclareMathOperator{\sgn}{sgn}
\newcommand{\doi}[2]{\href{https://doi.org/#1}{\emph{#2}}}
\newcommand{\arxiv}[1]{\href{https://arxiv.org/abs/#1}{\mbox{arXiv:#1}}}

\makeatletter
\@namedef{subjclassname@2020}{2020 Mathematics Subject Classification}
\renewcommand{\keywordsname}{Keywords}
\def\@setsubjclass{%
  {\itshape\subjclassname:}\enspace\@subjclass\@addpunct.}
\def\@setkeywords{%
  {\itshape\keywordsname:}\enspace\@keywords\@addpunct.}
\makeatother

\title[Multiplicity and bifurcation in the even $L_p$ Minkowski problem]
  {Multiplicity and bifurcation\\
   in the even $L_p$ Minkowski problem}

\author[Zhenzhou Feng, Wenchuan Hu, Junjie Shan]
  {Zhenzhou Feng, Wenchuan Hu, Junjie Shan$^{*}$}

\address{School of Mathematics, Sichuan University,
Chengdu, Sichuan, 610064, P. R. China}
\email{shanjjmath@163.com}

\date{}
\subjclass[2020]{52A38, 52B11, 47H11}
\keywords{$L_p$ Minkowski problem, negative $p$, multiplicity,
bifurcation, topological degree}
\thanks{$^{*}$\,Corresponding author}

\begin{document}
\raggedbottom

\begin{abstract}
	In this paper, we study the multiplicity and bifurcation of
	solutions to the even $L_p$ Minkowski problem for $p<0$.
We prove that for a residual set of even probability measures
on $S^{n-1}$, the problem admits infinitely many affinely
inequivalent solutions for every $p<0$.
For any compact interval $I\subset(-\infty,0)$ and any
positive integer $N$, we also obtain a weakly dense family
of even probability measures with positive polynomial
densities, each admitting at least $N$ affinely inequivalent
solutions for every $p\in I$.
When the prescribed measure has finite support, the solutions
for sufficiently negative $p$ correspond bijectively to the
origin-symmetric subsets of its support that span $\R^n$.
	For $n+1$ antipodal pairs in general position with nearly
	equal masses, there are exactly $n+2$ solutions near
	$-\infty$ and $2^{n+1}-n-2$ near zero. For generic masses
	in this range, the solution set has at least $2^n-n$ fold
	points.
\end{abstract}

\maketitle

\section{Introduction}\label{sec:intro}

The classical Minkowski problem asks which finite Borel measures
on the unit sphere $S^{n-1}$ are surface area measures of convex
bodies in $\R^n$, $n\ge2$. Lutwak~\cite{Lutwak} introduced its
$L_p$ extension as part of the $L_p$ Brunn--Minkowski theory.
For a survey, see Huang, Yang and Zhang~\cite{HYZ}.

In the even $L_p$ Minkowski problem, given a nonzero finite even
Borel measure $\mu$ on $S^{n-1}$, one seeks an origin-symmetric
convex body $K$ in $\R^n$ such that
\begin{equation}\label{eq:problem}
	S_p(K,\cdot)=\mu,\qquad dS_p(K,\cdot)=h_K^{1-p}\,dS_K,
\end{equation}
where $S_p(K,\cdot)$ is the $L_p$ surface area measure of $K$,
and $h_K$ and $S_K$ are its support function and surface area
measure, respectively.

At $p=1$, Minkowski's theorem~\cite{Schneider} gives uniqueness
in the origin-symmetric class. For $p>1$, solutions are unique
up to dilation if $p=n$ and unique otherwise~\cite{HLYZ,Lutwak}.
Lutwak, Yang and Zhang~\cite{LYZ} solved the even problem for
$p\ge1$ with $S_p(K,\cdot)$ normalized by the volume of $K$.
For $0<p<1$, every finite even Borel measure not concentrated
on a great subsphere admits a unique origin-symmetric
solution~\cite{Haberl,LSX}.

The case $p=0$ is the logarithmic Minkowski problem.
An existence criterion for origin-symmetric solutions was
obtained for polygons by Stancu~\cite{Stancu} and in all
dimensions by B\"or\"oczky, Lutwak, Yang and Zhang~\cite{BLYZ}.
For the logarithmic Brunn--Minkowski inequality,
see~\cite{BL,LSX,OAI}. In the plane, non-even data
can give rise to multiple solutions~\cite{Yagisita}, including
arbitrarily many with a common axis of symmetry~\cite{NS}.

For $-n<p<0$, the even $L_p$ Minkowski problem admits a
solution for every nonzero nonnegative even density in
$L^{n/(n+p)}(S^{n-1})$~\cite{BBCY}. See also Chou and
Wang~\cite{CW} and, for a curvature flow approach, Bryan,
Ivaki and Scheuer~\cite{BIS}.
The case $p=-n$ is the centro-affine Minkowski problem.
Chou and Wang~\cite{CW} found an obstruction to existence.
For existence results under rotational or mirror symmetry,
see~\cite{JLZ,LJ,LW}.
For $p<-n$, Guang, Li and Wang~\cite{GLW} proved that the
general $L_p$ Minkowski problem admits a solution for every
density bounded above and below by positive constants.

The aim of this paper is to study the multiplicity of solutions
to the even $L_p$ Minkowski problem for $p<0$ and their
bifurcation as $p$ varies.

For the general $L_p$ Minkowski problem, He, Li and
Wang~\cite{HLW} constructed, for each $p<1-n$ and each
positive integer $N$, a smooth positive density admitting
at least $N$ smooth solutions.
In the even case, Jian, Lu and Wang~\cite{JLW} constructed,
for each $-n<p<0$, an even measure admitting at least two
origin-symmetric solutions. Li, Liu and Lu~\cite{LLL}
extended this result to every $p<0$.

At $p=-n$, all origin-centered ellipsoids of a given volume
have the same $L_{-n}$ surface area measure and are affinely
equivalent. Li~\cite{Li} constructed a positive even H\"older
continuous density admitting infinitely many origin-symmetric
solutions, no two of which are related by a linear map of
determinant one.

For each $q\in(-n,0)$, Milman~\cite{Milman} found an
origin-symmetric convex body $K$ such that $S_p(K,\cdot)$
admits a second origin-symmetric solution for every $p\in(-n,q)$.
B\"or\"oczky and Saroglou~\cite{BS} proved that such bodies are
dense among origin-symmetric convex bodies in the Hausdorff metric.

Our first result shows that a single even measure can admit
infinitely many affinely inequivalent solutions for every
$p<0$. In fact, this holds for a residual set of even
probability measures on $S^{n-1}$.

Two convex bodies are \textit{affinely equivalent} if one is
the image of the other under an invertible affine map.
For origin-symmetric convex bodies $K$ and $L$, this is
equivalent to $L=AK$ for some invertible linear map $A$.

Let $\mathcal P_e$ be the space of even probability measures
on $S^{n-1}$ with the weak topology. A subset of $\mathcal P_e$
is \textit{residual} if it contains a countable intersection
of open dense sets.  By the Baire category theorem, every
residual subset of $\mathcal P_e$ is dense.  Write $\sigma$ for spherical Lebesgue
measure on $S^{n-1}$.

\begin{theorem}\label{thm:many}
	\leavevmode
	\begin{enumerate}
		\item For every $\mu$ in a residual subset of $\mathcal P_e$,
		\eqref{eq:problem} has infinitely many solutions for every
		$p<0$. For each such $\mu$, solutions $K$ and $L$ at
		exponents $p,q<0$, respectively, are affinely equivalent
		only if $p=q$ and $K=L$.
		
		\item Let $I\subset(-\infty,0)$ be a compact interval and $N$
		a positive integer. Every nonempty open subset of $\mathcal P_e$
		contains a measure $d\mu=f\,d\sigma$, with $f$ a positive even
		polynomial on $S^{n-1}$, for which \eqref{eq:problem} has at
		least $N$ affinely inequivalent solutions for every $p\in I$.
	\end{enumerate}
\end{theorem}

For constant densities, the ball is the unique
origin-symmetric solution for $-n<p<0$~\cite{Andrews,BCD}
and for $p$ sufficiently close to $-n$ from
below~\cite{Andrews,LL,Raj,Wan}. For fixed $-1<p<0$ and
$0<\gamma<1$, uniqueness persists for even densities
sufficiently close to a positive constant in the
$C^\gamma(S^{n-1})$ norm~\cite{BCLS}. Part~\textup{(2)}
shows, however, that the number of affinely inequivalent
solutions is unbounded in every weak neighborhood of the
uniform probability measure, even for positive polynomial
densities. All solutions for such densities have real
analytic support functions.

We next consider the discrete $L_p$ Minkowski problem.
Under assumptions excluding antipodal pairs, Zhu proved
existence for $p=-n$~\cite{ZhuCA} and subsequently for
all $p<0$~\cite{Zhu}. The third author~\cite{Shan} established a homological
existence criterion for $p<0$ and proved that a discrete
even measure admits a solution if and only if its support
spans $\R^n$. We show that the support also determines
the exact number of solutions for all sufficiently
negative $p$.

Counting these solutions with signs yields a degree formula
valid for every $p<0$. We use this formula both to prove
Theorem~\ref{thm:many} and to study the connected components
of the solution set.

Let $U=\{u_1,\ldots,u_m\}\subset S^{n-1}$ span $\R^n$, with
$u_i\ne\pm u_j$ for $i\ne j$, and let
\begin{equation}\label{eq:atomic}
	\mu=\sum_{i=1}^m\alpha_i(\delta_{u_i}+\delta_{-u_i}),
	\qquad \alpha_1,\ldots,\alpha_m>0,
\end{equation}
where $\delta_u$ is the Dirac measure at $u$ and $\alpha_i$ is
the mass of each of the two atoms at $\pm u_i$. For fixed $U$,
we say that a property holds for \textit{generic} masses if
it holds for all $(\alpha_1,\ldots,\alpha_m)$ in an open subset
of full Lebesgue measure in $(0,\infty)^m$.

Every solution $K$ for $\mu$ is a polytope with outer
facet normals $\pm u_1,\ldots,\pm u_m$. Let $N_\mu(p)$ denote
the number of origin-symmetric solutions of \eqref{eq:problem}.
For fixed $\mu$, the solution set consists of all pairs $(p,K)$
satisfying \eqref{eq:problem} with $p<0$. We use the usual
topology in $p$ and the Hausdorff metric in $K$, and consider
the projection $(p,K)\mapsto p$.

We write $\#$ for cardinality, set $[m]=\{1,\ldots,m\}$ and let
\[
\JJ(U)=\{J\subset[m]:\operatorname{span}\{u_j:j\in J\}=\R^n\}.
\]

\begin{theorem}\label{thm:far}
	Let $\mu$ be as in \eqref{eq:atomic}, with $U$ fixed.
	\begin{enumerate}
	\item For any fixed masses, $N_\mu(p)=\#\JJ(U)$ for all
	sufficiently negative $p$.
		\item For generic masses, $N_\mu(p)<\infty$ for every
		$p<0$, and at least
		\[
		\left|\sum_{J\in\JJ(U)}(-1)^{m-|J|}\right|
		\]
		connected components of the solution set project onto
		$(-\infty,0)$.
	\end{enumerate}
\end{theorem}

We say that $U$ is in \textit{general position} if any $n$
vectors in $U$ are linearly independent. In this case, the
count in part~\textup{(1)} is $\sum_{j=n}^m\binom mj$ and
the lower bound in part~\textup{(2)} is $\binom{m-1}{n-1}$.
In particular, for such $U$ and generic masses,
\[
N_\mu(p)\ge\binom{m-1}{n-1}
\qquad\text{for every }p<0.
\]

We now turn to bifurcation. For $m=n$, the unique solution
is a parallelotope for every $p<0$. Thus $m=n+1$ is the first
case in which $N_\mu(p)$ can vary with $p$. We study this case
by comparing the solutions and their Morse indices as
$p\to-\infty$ and as $p\uparrow0$.

Writing $h_i=h_K(u_i)$ for the support numbers of $K$,
we identify each solution pair $(p,K)$ with
$(p,h_1,\ldots,h_m)$.
A solution pair $(p_0,K_0)$ is called a \textit{fold point}
if the solution set is a smooth curve near $(p_0,K_0)$
and $p$ has a nondegenerate local extremum there along
the curve. Thus, as $p$ passes through $p_0$, two solutions
near $K_0$ appear or disappear.

\Needspace{17\baselineskip}
\begin{theorem}\label{thm:zero}
	Let $\mu$ be as in \eqref{eq:atomic}, with $m=n+1$ and
	$U$ in general position.
	\begin{enumerate}
		\item There exists $\eta_n>0$, depending only on $n$, such that
		if
		\begin{equation}\label{eq:near}
			\max_i\alpha_i<(1+\eta_n)\min_i\alpha_i,
		\end{equation}
		then
		\[
		N_\mu(p)=
		\begin{cases}
			n+2 & \text{for all sufficiently negative }p,\\
			2^{n+1}-n-2 & \text{for }p<0\text{ sufficiently close to }0.
		\end{cases}
		\]
		For generic masses satisfying \eqref{eq:near}, the solution set
		has at least $2^n-n$ fold points. This bound is sharp in the plane.
		
		\item For each fixed $U$, there exists $0<\delta_U\le\eta_n$
		such that if the masses are distinct and
		$\max_i\alpha_i<(1+\delta_U)\min_i\alpha_i$, then the solution
		set has precisely $2^n$ noncompact connected components,
		exactly $n$ of which project onto $(-\infty,0)$.
	\end{enumerate}
\end{theorem}

Part~\textup{(2)} shows that the lower bound in
Theorem~\ref{thm:far}\textup{(2)} is sharp for $m=n+1$.

The proofs of all three theorems begin with the study of
the discrete problem as $p\to-\infty$. Each branch of
solutions is determined by the pairs of opposite facets
that disappear in the limit. The number of such pairs
equals the Morse index of the solution
(Proposition~\ref{prop:far}). For limiting shapes in the
case of constant density, see Andrews~\cite{Andrews} in
the plane and Du, Wang and Zhu~\cite{DWZ} in higher
dimensions.

These indices determine the Brouwer degree for sufficiently
negative $p$ and hence, by homotopy invariance, for all
$p<0$. For generic masses, this degree counts, with signs,
the connected components projecting onto $(-\infty,0)$.

To prove Theorem~\ref{thm:many}, we use the Leray--Schauder
degree to compare measures with different supports. Adding
small equal masses at two new antipodal points increases
the absolute value of the total degree without changing
the degree near the original solutions. This yields
solutions with arbitrarily large ratios of circumradius
to inradius.

For $m=n+1$, we represent the solutions as central sections
of boxes in $\R^{n+1}$. Comparing the side lengths allows
us to classify the branches near $p=0$ and determine which
branches lie in the same connected component. The lower
bound on the number of fold points follows by comparing
the numbers of solutions of each Morse index at the two
ends of $(-\infty,0)$.

For three fixed pairs of antipodal normals in the plane
and distinct masses with ratios sufficiently close to one,
$N_\mu(p)$ takes the successive values $4,3,2,3,4$ as $p$
increases, with one fold on each side of $p=-1$
(Theorem~\ref{thm:plane-folds}).

\Needspace{12\baselineskip}
\section{Preliminaries}\label{sec:normals}

Let $B^n$ be the unit ball in $\R^n$. Write $V$ for volume and
$\omega_n=V(B^n)$. For background on convex bodies, see
Schneider~\cite{Schneider}.

A \textit{convex body} $K$ is a compact convex set with nonempty
interior. It is \textit{origin-symmetric} if $K=-K$. Its support
function is given by
\[
 h_K(u)=\max\{\langle x,u\rangle:x\in K\},\qquad u\in S^{n-1}.
\]
The Hausdorff distance between convex bodies $K$ and $L$ is
$\|h_K-h_L\|_\infty$. For an origin-symmetric body $K$, we write
$e(K)=\max h_K/\min h_K$ for its \textit{eccentricity}, the
ratio of its circumradius to its inradius.

Let $\nu_K$ be the outer unit normal map, defined at
$\mathcal H^{n-1}$-almost every point of $\partial K$, where
$\mathcal H^{n-1}$ denotes $(n-1)$-dimensional Hausdorff measure.
The surface area measure of $K$ is
\[
S_K(\omega)=\mathcal H^{n-1}(\nu_K^{-1}(\omega))
\qquad\text{for Borel sets }\omega\subset S^{n-1}.
\] A Borel measure $\mu$
on $S^{n-1}$ is \textit{even} if $\mu(\omega)=\mu(-\omega)$ for every
Borel set $\omega\subset S^{n-1}$. For an origin-symmetric $K$,
$S_p(K,\cdot)$ is even and satisfies
\begin{equation}\label{eq:measure}
 S_p(cK,\cdot)=c^{n-p}S_p(K,\cdot),\qquad c>0.
\end{equation}

\subsection{Polytopes with prescribed facet normals}
Let $\mu$ be given by \eqref{eq:atomic}. If $K$ solves
\eqref{eq:problem}, then $dS_K=h_K^{p-1}\,d\mu$.
Hence $K$ is a polytope whose outer unit facet normals are
precisely $\pm u_1,\ldots,\pm u_m$~\cite[Lemma~2.1]{Shan}.

Write $\R_+^m=(0,\infty)^m$. For $h=(h_1,\ldots,h_m)\in\R_+^m$,
let
\[
 P(h)=\{x\in\R^n:|\langle x,u_i\rangle|\le h_i,\ i\in[m]\}.
\]
For $J\in\JJ(U)$, put
\begin{equation}\label{eq:Q}
	Q_J=\{x\in\R^n:|\langle x,u_j\rangle|\le1
	\text{ for all }j\in J\}.
\end{equation}
Let $V(h)=V(P(h))$ and let $A_i(h)$ be the area of the section
$P(h)\cap\{x:\langle x,u_i\rangle=h_i\}$, taken to be zero if
it is not a facet. The map $h\mapsto P(h)$ is continuous in the Hausdorff
metric. Since the possible facet normals form a fixed
finite set, each $A_i$ is continuous by the weak continuity
of surface area measures~\cite[Section~4.2]{Schneider}.

We have $h_{P(h)}(u_i)\le h_i$, with equality whenever
$A_i(h)>0$. The set
\[
\mathcal D=\{h\in\R_+^m:A_i(h)>0\text{ for all }i\in[m]\}
\]
is an open convex cone containing $\mathbf1=(1,\ldots,1)$.
Indeed, $A_i(h)>0$ if and only if there exists $x\in\R^n$
such that
\begin{equation}\label{eq:facet-presence}
	\langle x,u_i\rangle=h_i,\qquad
	|\langle x,u_j\rangle|<h_j
	\quad\text{for all }j\ne i.
\end{equation}

The map $A\colon\mathcal D\to\R_+^m$, $A(h)=(A_1(h),\ldots,A_m(h))$,
is bijective. Indeed, for each $i$ prescribe the same positive
area for the facets with normals $u_i$ and $-u_i$. Since $U$ spans
$\R^n$, Minkowski's theorem~\cite{Schneider} gives a polytope
unique up to translation. The polytope and its reflection in the
origin have the same surface area measure. Hence the polytope
has a unique origin-symmetric translate.

Since $h_i$ is the common support number in the directions
$\pm u_i$, we have $\partial V/\partial h_i=2A_i(h)$.
We show that the Jacobian matrix
\[
H(h)=DA(h)=\tfrac12\nabla^2 V(h)
\]
has one positive and $m-1$ negative eigenvalues.

To this end, let $\widetilde V(x,y)$ denote the volume of
the polytope with support numbers $x_i$ and $y_i$ in the
directions $u_i$ and $-u_i$, respectively.
By Izmestiev~\cite[Appendix]{Iz}, $\widetilde V$ is $C^2$
as long as all $2m$ facets are present. Its Hessian has
exactly one positive eigenvalue, and its kernel consists
of the variations induced by translations.

Since the partial derivatives of $\widetilde V$ are the
corresponding facet areas, we have
$\nabla\widetilde V(h,h)=(A(h),A(h))$. Differentiating gives
\[
\nabla^2\widetilde V(h,h)
\begin{pmatrix} v\\ v \end{pmatrix}
=
\begin{pmatrix} H(h)v\\ H(h)v \end{pmatrix},
\qquad v\in\R^m.
\]
Thus $H(h)$ has at most one positive eigenvalue.
It is nonsingular since translations induce variations
of the form $(w,-w)$. By homogeneity,
\[
2h^{\mathsf T}H(h)h=n(n-1)V(h)>0,
\]
which proves the claim.

The inverse function theorem now shows that $A$ is a $C^1$
diffeomorphism. Moreover, $H_{ij}(h)\ge0$ for $i\ne j$,
since increasing $h_j$ can only enlarge the section
defining $A_i(h)$.

There is a finite union $W$ of hyperplanes in $\R^m$ such
that $V$ is polynomial on each component of
$\mathcal D\setminus W$. Indeed, by~\cite[Lemma~2.2]{BCH}
and continuity, $\widetilde V$ is polynomial on each cone
of a finite polyhedral subdivision of the positive orthant.
The assertion follows by restricting this subdivision to
the diagonal $x=y$. Since there are only finitely many
such polynomials and $H$ is continuous, $H$ is bounded on
bounded subsets of $\mathcal D$.

\subsection{The discrete equation}
Let $p<0$ and put $r=-p$. Write $\alpha=(\alpha_1,\ldots,\alpha_m)$
for the masses in \eqref{eq:atomic}. Since the surface area
measure of $P(h)$ assigns mass $A_i(h)$ to each of $u_i$ and
$-u_i$, equation \eqref{eq:problem} takes the form
\begin{equation}\label{eq:M}
 M_p(h)=\alpha,\qquad M_{p,i}(h)=h_i^{1-p}A_i(h),\qquad h\in\mathcal D,
\end{equation}
where $M_p=(M_{p,1},\ldots,M_{p,m})$.

For $m=n$, $P(h)$ is a parallelotope and $2h_iA_i(h)=V(h)$
for each $i$. Hence \eqref{eq:M} determines the ratios
$h_i/h_j=(\alpha_i/\alpha_j)^{1/r}$ and \eqref{eq:measure}
determines the scale.

To compute the local degree of $M_p$, we use a variational
formulation. Since $\nabla V=2A$, the solutions of \eqref{eq:M}
are precisely the critical points of
\begin{equation}\label{eq:phi}
 \Phi_{p,\alpha}(h)=V(h)+\frac2r\sum_{i=1}^m\alpha_i h_i^{-r},
 \qquad h\in\mathcal D.
\end{equation}
Let $\diag(v_i)$ denote the diagonal matrix with entries $v_i$.
For $h\in\mathcal D$, put
\[
 H_p(h)=H(h)+(1-p)\diag\big(A_i(h)/h_i\big).
\]
Differentiating \eqref{eq:M} and \eqref{eq:phi} gives
\begin{equation}\label{eq:linearization}
 \begin{aligned}
 DM_p(h)&=\diag(h_i^{1-p})H_p(h) &&\text{for }h\in\mathcal D,\\
 \tfrac12\nabla^2\Phi_{p,\alpha}(h)&=H_p(h) &&\text{if }M_p(h)=\alpha.
 \end{aligned}
\end{equation}
A solution $h$ of \eqref{eq:M} is called \textit{nondegenerate}
if $H_p(h)$ is nonsingular and \textit{singular} otherwise.
Its \textit{Morse index} is the number of negative eigenvalues
of $H_p(h)$, counted with multiplicity. By \eqref{eq:linearization}, at a nondegenerate solution
$h$ of Morse index $k$, the local Brouwer degree of $M_p$
is given by
\begin{equation}\label{eq:local-degree}
	\sgn\det DM_p(h)=(-1)^k.
\end{equation}

\Needspace{8\baselineskip}
The next lemma allows us to vary $p$ and $\alpha$ in computing the degree.

\begin{lemma}\label{lem:proper}
The map $(p,h)\mapsto(p,M_p(h))$ from $(-\infty,0)\times\mathcal D$
to $(-\infty,0)\times\R_+^m$ is proper, that is, inverse images of
compact sets are compact. As $p\to-\infty$, the solutions of
\eqref{eq:M} remain bounded and $\min_i h_i\to1$, uniformly for
$\alpha$ in compact subsets of $\R_+^m$.
\end{lemma}

\begin{proof}
Let $\alpha$ range over a compact subset of $\R_+^m$ and let
$r=-p$ be bounded away from zero. The two pyramids with apex at
the origin and bases the facets with normals $\pm u_i$ have total
volume $2h_iA_i(h)/n$. Summing over $i$ and using \eqref{eq:M},
we obtain
\begin{equation}\label{eq:fractions}
 nV(h)=2\sum_{i=1}^m h_iA_i(h)=2\sum_{i=1}^m\alpha_i h_i^{-r}.
\end{equation}

Relabel the pairs so that $h_1\le\cdots\le h_m$. Let $k$ be the
least integer for which $u_1,\ldots,u_k$ span $\R^n$. Then
$u_1,\ldots,u_{k-1}$ span a hyperplane. By the subspace
concentration inequality for origin-symmetric polytopes~\cite{HLL,HSW},
the first $k-1$ pairs of pyramids have
total volume at most $(n-1)V(h)/n$. Hence
\[
 \alpha_1 h_1^{-r}\le\tfrac n2 V(h)
 \le n\sum_{i=k}^m\alpha_i h_i^{-r}
 \le n h_k^{-r}\sum_{i=k}^m\alpha_i.
\]
Thus $(h_k/h_1)^r$ is bounded, and so is $h_k/h_1$ since $r$
is bounded away from zero.

Let $C_U$ be the largest circumradius of the polytopes $Q_J$
in \eqref{eq:Q}. Since $\{1,\ldots,k\}\in\JJ(U)$, we have
\[
 h_1 B^n\subset P(h)\subset h_k Q_{\{1,\ldots,k\}}
 \subset C_U h_k B^n.
\]
Thus $V(h)/h_1^n$ is bounded above and away from zero. By
\eqref{eq:fractions},
\[
 2\alpha_1\le nV(h)h_1^r\le 2\sum_{i=1}^m\alpha_i.
\]
Dividing by $nV(h)/h_1^n$ gives uniform upper and positive lower
bounds for $h_1^{n+r}$. Hence $h_1\to1$ uniformly as $r\to\infty$.
Since $h_1\le h_i\le C_U h_k$, all support numbers are bounded
above and away from zero.

When $p$ ranges over a compact subinterval of $(-\infty,0)$,
$A_i(h)=\alpha_i h_i^{p-1}$ is also bounded away from zero
for each $i$. By continuity of the facet areas, every limit of the support
vectors belongs to $\mathcal D$. This proves properness.
\end{proof}

\section{Counting solutions for discrete measures}\label{sec:negative}

\subsection{The limit as \texorpdfstring{$p\to-\infty$}{p tends to minus infinity}}
Let $\mu$ be given by \eqref{eq:atomic}. To prove part~\textup{(1)}
of Theorem~\ref{thm:far}, we determine the possible limits of the
solutions and compute the degree near each limit.

For $J\in\JJ(U)$, let $h^J=(h_i^J)_{i=1}^m$ be the vector of
support numbers of the polytope $Q_J$ defined in \eqref{eq:Q}.
Thus $h_i^J=h_{Q_J}(u_i)$ for every $i\in[m]$. We have $h_i^J=1$
for $i\in J$ and $h_i^J>1$ for $i\notin J$, since in the latter
case $u_i$ lies in the interior of $Q_J$.

\Needspace{8\baselineskip}
\begin{proposition}\label{prop:far}
Let $\alpha$ range over a relatively compact open subset of
$\R_+^m$. There exist pairwise disjoint neighborhoods of
$h^J$, $J\in\JJ(U)$, in $\R_+^m$ such that, for all
sufficiently negative $p$, \eqref{eq:M} has exactly one
solution in each neighborhood and none elsewhere.
The solution near $h^J$ is nondegenerate of Morse index $m-|J|$.
It is a $C^1$ function of $(p,\alpha)$ and converges to $h^J$
uniformly in $\alpha$ as $p\to-\infty$.
\end{proposition}

\begin{proof}
	Let $p_\ell\to-\infty$ and let $h^{(\ell)}\in\mathcal D$
	satisfy $M_{p_\ell}(h^{(\ell)})=\alpha^{(\ell)}$, where
	$\alpha^{(\ell)}$ belongs to the given set.
	By Lemma~\ref{lem:proper}, passing to a subsequence, we may
	assume that $h^{(\ell)}\to h^*$ with $\min_i h_i^*=1$.
	Since $P(h^{(\ell)})\to P(h^*)$ in the Hausdorff metric,
	we have $h_i^*=h_{P(h^*)}(u_i)$ for every $i$.
	Let $J=\{i:h_i^*=1\}$. For $j\in J$, the point $u_j$ lies
	in the relative interior of the facet of $P(h^*)$ with
	normal $u_j$, since $|\langle u_j,u_i\rangle|<1$ for $i\ne j$.
	For $i\notin J$, we have $h_i^*>1$ and hence
	\[
	A_i(h^{(\ell)})=\alpha_i^{(\ell)}
	(h_i^{(\ell)})^{p_\ell-1}\to0.
	\]
	By continuity of the facet areas, the facet normals of
	$P(h^*)$ are precisely $\pm u_j$, $j\in J$. Since $P(h^*)$
	is bounded, $J\in\JJ(U)$. Thus $P(h^*)=Q_J$ and $h^*=h^J$.

We next isolate the limits in disjoint boxes. Choose $0<\varepsilon<1$
and $R>0$ so that
\[
 (1+2\varepsilon)|\langle u_i,u_j\rangle|<1-\varepsilon
 \quad(i\ne j),\qquad
 R>(1+\varepsilon)\max_{J\in\JJ(U),\,i\in[m]}h_i^J.
\]
For each $J\in\JJ(U)$ put $I=[m]\setminus J$ and consider the box
\[
 1-\varepsilon<h_j<1+\varepsilon\quad(j\in J),\qquad
 1+2\varepsilon<h_i<R\quad(i\in I).
\]
It contains $h^J$, since $(1+2\varepsilon)u_i$ is interior to
$Q_J$ for $i\in I$. By the preceding limit argument, all solutions
lie in these boxes for sufficiently negative $p$.

Fix one such box. While $h^J$ need not belong to $\mathcal D$,
\eqref{eq:M} defines $M_p$ continuously on the closed box.
Every zero of $M_p-\alpha$ lies in $\mathcal D$ since all $\alpha_i>0$.

The areas $A_i$ are bounded on the closed box. If $h_i\le1+2\varepsilon$,
the choice of $\varepsilon$ ensures that the section defining $A_i(h)$
contains an $(n-1)$-dimensional ball of fixed positive radius
centered at $h_i u_i$. Thus $A_i(h)$ is bounded away from zero
on this part of the box. For $i\in I$ we also have $A_i(h)=0$
on $h_i=R$, since $P(h)\subset(1+\varepsilon)Q_J$.

It follows that for sufficiently negative $p$ and $j\in J$,
$M_{p,j}-\alpha_j$ is negative on $h_j=1-\varepsilon$ and positive
on $h_j=1+\varepsilon$. For $i\in I$, $M_{p,i}-\alpha_i$ is
positive on $h_i=1+2\varepsilon$ and negative on $h_i=R$.
Let $a$ be the center of the box and define
$G\colon\R^m\to\R^m$ by
\[
G_i(h)=
\begin{cases}
	h_i-a_i,&i\in J,\\
	a_i-h_i,&i\in I.
\end{cases}
\]
By the above sign conditions, the homotopy
$(1-t)(M_p-\alpha)+tG$, $0\le t\le1$, has no zeros on
the boundary of the box. Hence, by homotopy invariance,
the degree of $M_p-\alpha$ on the box is
$\sgn\det DG=(-1)^{|I|}$.

We now show that every solution in the box is nondegenerate of
Morse index $|I|$.
The principal submatrix of $H_p(h)$ indexed by $J$ is positive
definite for sufficiently negative $p$. Indeed, $H$ is bounded
on the intersection of the box with $\mathcal D$, while the
diagonal terms $(1-p)A_j(h)/h_j$, $j\in J$, tend uniformly to
infinity.

Suppose $I\ne\varnothing$. We use the concavity of $\log M_{p,i}$
to prove that the principal submatrix indexed by $I$ is negative
definite. For $h,z\in\mathcal D$ and $0<t<1$ we have
$(1-t)P(h)+tP(z)\subset P((1-t)h+tz)$. The same inclusion
holds for the facets with normal $u_i$. By the Brunn--Minkowski
inequality, $A_i^{1/(n-1)}$ is concave on $\mathcal D$. Hence
$\log M_{p,i}=(1-p)\log h_i+\log A_i$ is concave.

Fix a solution $h$ in the box. Put $z_j=h_j$ for $j\in J$ and
$z_i=1+2\varepsilon$ for $i\in I$.
Then $z\in\mathcal D$ by the lower bound for the facet areas.
For each $i\in I$, $z$ lies on the lower face $h_i=1+2\varepsilon$,
so $M_{p,i}(z)>\alpha_i=M_{p,i}(h)$. With $v=h-z$, concavity
and \eqref{eq:linearization} give
\[
 0<\log\frac{M_{p,i}(z)}{M_{p,i}(h)}
 \le D(\log M_{p,i})(h)[z-h]
 =-\frac{(H_p(h)v)_i}{A_i(h)},\qquad i\in I.
\]
Since $v_j=0$ for $j\in J$ and $v_i>0$ for $i\in I$, the symmetric
matrix $\big(v_i(H_p(h))_{ik}v_k\big)_{i,k\in I}$ has strictly
negative row sums $v_i(H_p(h)v)_i$. Its off-diagonal entries
are nonnegative since $H_{ik}\ge0$ for $i\ne k$. It is therefore
negative definite by strict diagonal dominance, and so is the
principal submatrix of $H_p(h)$ indexed by $I$.

Thus $H_p(h)$ has at least $|J|$ positive and at least $|I|$
negative eigenvalues. Since $|J|+|I|=m$, the solution is
nondegenerate of Morse index $|I|$. The solutions in the box
form a compact discrete set and hence are finite in number.
By \eqref{eq:local-degree}, each contributes $(-1)^{|I|}$ to
the degree. Since this is the degree on the box, there is
exactly one solution.

The implicit function theorem gives the $C^1$ dependence on
$(p,\alpha)$. The only possible limit in the closed box is $h^J$,
which proves uniform convergence.
\end{proof}

By Proposition~\ref{prop:far}, the solutions of Morse index $k$
for sufficiently negative $p$ correspond to the spanning subsets
of $U$ with $m-k$ elements. In general position there are
$\binom{m}{k}$ such solutions for $0\le k\le m-n$. This proves
part~\textup{(1)} of Theorem~\ref{thm:far}.

\subsection{The Brouwer degree}
We now compute the degree of $M_p$ for all $p<0$. For an
application of degree theory to the discrete dual Minkowski
problem, see Monahan~\cite{Monahan}.

Let $\Omega$ be a relatively compact open subset of $\mathcal D$
containing all solutions of \eqref{eq:M}. Such a set exists by
Lemma~\ref{lem:proper}. By excision, the Brouwer degree
$\deg(M_p,\Omega,\alpha)$ is independent of the choice of $\Omega$.

\Needspace{12\baselineskip}
\begin{proposition}\label{prop:degree}
For every $p<0$ and $\alpha\in\R_+^m$,
\begin{equation}\label{eq:degree}
 \deg(M_p,\Omega,\alpha)=d_U:=\sum_{J\in\JJ(U)}(-1)^{m-|J|}.
\end{equation}
If $U$ is in general position, then
\begin{equation}\label{eq:gp}
 d_U=(-1)^{m-n}\binom{m-1}{n-1}.
\end{equation}
\end{proposition}

\begin{proof}
For fixed $\alpha$ and any compact interval of negative exponents,
Lemma~\ref{lem:proper} gives a common $\Omega$. The degree is thus
independent of $p$ by homotopy invariance. For sufficiently
negative $p$, Proposition~\ref{prop:far} gives \eqref{eq:degree}.
In general position the sum is $\sum_{k=0}^{m-n}(-1)^k\binom{m}{k}$,
giving \eqref{eq:gp} by Pascal's identity.
\end{proof}

The degree has a homological interpretation. The sets of indices
of the disappearing pairs of facets form the simplicial complex
\[
 \Delta_U=\{I\subset[m]:[m]\setminus I\in\JJ(U)\},
\]
since deleting fewer pairs preserves the spanning property.
By Proposition~\ref{prop:far}, for sufficiently negative $p$ each
face $I$, including the empty face, corresponds to a solution of
index $|I|$. Thus $d_U=\sum_{I\in\Delta_U}(-1)^{|I|}$ is the
negative of the reduced Euler characteristic of $\Delta_U$.
By the proof of~\cite[Lemma~2.4]{Shan}, the reduced homology
group $\widetilde H_k(\Delta_U;\mathbb Z_2)$ over the field
$\mathbb Z_2$ is nonzero precisely when $k=m-n-1$.
The Euler--Poincar\'e formula gives
\begin{equation}\label{eq:euler}
 (-1)^{m-n}d_U
 =\dim_{\mathbb Z_2}\widetilde H_{m-n-1}(\Delta_U;\mathbb Z_2)>0,
\end{equation}
with $\widetilde H_{-1}(\{\varnothing\};\mathbb Z_2)=\mathbb Z_2$
when $m=n$.

Adding a new pair of normals strictly increases $|d_U|$. To see
this, let $v\in S^{n-1}$ with $v\ne\pm u_i$ for every $i$.
Let $U_v$ consist of one unit vector
on each distinct line obtained by projecting the lines $\R u_i$
onto $v^\perp$. Then $U_v$ spans $v^\perp$ and
\begin{equation}\label{eq:add}
 |d_{U\cup\{v\}}|=|d_U|+|d_{U_v}|,
\end{equation}
where $d_{U_v}$ is defined by \eqref{eq:degree} in dimension
$n-1$ and equals one if $n=2$. Indeed, by \eqref{eq:degree}
and \eqref{eq:euler}, each spanning subset of size $k$ contributes
$(-1)^{k-n}$ to $|d_{U\cup\{v\}}|$. Those omitting $v$ give
$|d_U|$. Those containing $v$ correspond, after removing $v$,
to subsets whose projections span $v^\perp$, with sign
$(-1)^{(k-1)-(n-1)}$. A group of $s$ projections on the same
line contributes the factor $\sum_{j=1}^s(-1)^j\binom sj=-1$
when at least one is chosen. Thus repeated lines count as one,
which proves \eqref{eq:add}.

\subsection{Connected components for generic masses}\label{sec:global}
To prove part~\textup{(2)} of Theorem~\ref{thm:far}, we study the
projection of
\begin{equation}\label{eq:curve}
 \mathcal C_\alpha=\{(p,h)\in(-\infty,0)\times\mathcal D:M_p(h)=\alpha\}
\end{equation}
onto the $p$-axis. This projection is proper by Lemma~\ref{lem:proper}.
By Section~\ref{sec:normals}, $(p,h)\mapsto(p,P(h))$ is a
homeomorphism from $\mathcal C_\alpha$ onto the set of solution
pairs $(p,K)$. Its inverse is $(p,K)\mapsto(p,(h_K(u_i))_{i=1}^m)$.

\begin{proposition}\label{prop:generic}
For generic  masses, $\mathcal C_\alpha$ is a one-dimensional
$C^1$ submanifold. The singular solutions are precisely the
critical points of the projection onto the $p$-axis. There are
only finitely many such points, all of them folds. The Morse indices of the two solutions that coalesce at a fold differ by one.
\end{proposition}

\begin{proof}
Put $F(p,h)=M_p(h)$ and $g=\det D_hF$. We shall use $g$ as a
local parameter on $\mathcal C_\alpha$ near a singular solution.
By \eqref{eq:linearization},
\begin{equation}\label{eq:pencil}
 g(p,h)=\Big(\prod_{i=1}^m h_i^{1-p}\Big)\det H_p(h).
\end{equation}
For fixed $h$, the diagonal matrix $\Lambda=\diag(A_i(h)/h_i)$
is positive definite. Since
$\Lambda^{-1/2}H_p\Lambda^{-1/2}=\Lambda^{-1/2}H\Lambda^{-1/2}
+(1-p)\Id$ and $H$ is symmetric, $\det H_p$ is a polynomial of
degree $m$ in $p$. The multiplicity of each root $p_0$ equals $\dim\ker H_{p_0}$.

To control the exceptional masses for all $p<0$, we use
Wilkie's theorem and cell decomposition~\cite[Section~4.2 and
Theorem~5.2]{Wilkie}. We call a set
\textit{definable} if it can be described by a finite formula using
real constants, field operations, order, the exponential function
and quantifiers over the reals. A map is definable
if its graph is definable.
Every definable set is a finite union of connected $C^1$
submanifolds. Thus a discrete definable set is finite. If a
definable set has measure zero, the full-dimensional submanifolds
in such a decomposition of its complement form an open dense
set of full measure.

The linear conditions in \eqref{eq:facet-presence} show that
$\mathcal D$ is definable. Recall the finite union $W$ of
hyperplanes from Section~\ref{sec:normals}.
By convexity, each component of $\mathcal D\setminus W$ is the
intersection of $\mathcal D$ with open half-spaces bounded by
these hyperplanes. On each component $V$ is polynomial.
By continuity, the graph of $V$ is the closure in $\mathcal D\times\R$
of the union of these polynomial graphs.
Thus $V$ and its first two derivatives are definable, since limits
can be expressed by real quantifiers. The identity
$h_i^{1-p}=\exp((1-p)\log h_i)$ gives the definability of $F$ and $g$.

The map $F$ is $C^1$ on its domain and analytic where $h\notin W$.
Let $Z$ consist of the points $(p,h)$ with $g(p,h)=0$ for which
either $h\in W$ or $h\notin W$ and the Jacobian of $(F,g)$ is
singular. Both $Z$ and $F(Z)$
are definable. To show that $F(Z)$ has measure zero, decompose
$Z$ into finitely many $C^1$ submanifolds $S$, treating each
hyperplane in $W$ and the complement of $W$ separately.
The projection $(p,h)\mapsto h$
has finite fibers on $Z$ by \eqref{eq:pencil}. Thus $\dim S\le m$, and $\dim S\le m-1$ if
$S\subset(-\infty,0)\times W$. Indeed, at a point of
maximal rank of the projection on $S$, the constant rank theorem
would otherwise give a positive-dimensional fiber.

Suppose $D(F|_S)$ is onto at $(p,h)\in S$. Then $\dim S=m$
and $h\notin W$. Since $DF$ is onto and $g=0$, $D_hF$ has
rank $m-1$. Thus $p$ is a simple root of $\det H_p$ and
$\partial_p g\ne0$. As $g$ vanishes on $S$, we have
$\ker Dg=T_{(p,h)}S$. On this space $DF$ is an isomorphism,
so $D(F,g)$ is invertible, contrary to the definition of $Z$.
Since $\dim S\le m$, Sard's theorem~\cite{Sard} applies to
the $C^1$ map $F|_S$. Thus each $F(S)$ has measure zero,
and so does $F(Z)$.

We may therefore take $\alpha$ in an open dense subset of
$\R_+^m$ of full measure disjoint from $F(Z)$. At each singular
solution we have $h\notin W$ and $D(F,g)$ is invertible. At
every other solution $D_hF$ is invertible. Thus $DF$ is onto
along $\mathcal C_\alpha$, which is a one-dimensional $C^1$
submanifold. Its tangent line $\ker DF$ lies in the hyperplane
$dp=0$ precisely when $D_hF$ is singular. By the inverse function
theorem, each singular solution is an isolated solution of
$(F,g)=(\alpha,0)$. This system therefore has only finitely many
solutions by definability.

Near each singular solution the inverse function theorem gives
an analytic parametrization of the curve by $g(p,h)=t$.
Differentiating $(F,g)=(\alpha,t)$ and using Cramer's rule with
the variables ordered as $(p,h)$ gives
\begin{equation}\label{eq:cramer}
 \frac{dp}{dt}=\frac{(-1)^m t}{\det D(F,g)}.
\end{equation}
Thus $p$ has a nondegenerate extremum at $t=0$.
Since $DF$ is onto, $D_hF$ has rank $m-1$ at the fold,
and hence $\dim\ker H_p=1$. By \eqref{eq:pencil},
$\det H_p$ changes sign as $t$ passes through zero.
Thus the Morse indices of the two solutions differ by one.
\end{proof}

\begin{proof}[Proof of part~\textup{(2)} of Theorem~\ref{thm:far}]
Fix $\alpha$ as in Proposition~\ref{prop:generic}. Each fiber of
the projection onto the $p$-axis is discrete by the implicit
function theorem at regular points and by \eqref{eq:cramer} at
folds. It is compact by Lemma~\ref{lem:proper} and hence finite.

Choose $a<b<0$ so that $a<p<b$ at every fold point
$(p,h)\in\mathcal C_\alpha$. By \eqref{eq:degree} and
\eqref{eq:euler}, the projection
$\pi\colon\mathcal C_\alpha\to(-\infty,0)$, $\pi(p,h)=p$,
is onto. Over each of the intervals $(-\infty,a]$ and
$[b,0)$, $\pi$ is a proper local diffeomorphism and hence
a finite covering. Since each interval is contractible, its
preimage is a disjoint union of graphs. The set
$\pi^{-1}([a,b])$ is a compact one-dimensional manifold
with boundary. Its connected components are circles or arcs.
Each graph meets $\pi^{-1}([a,b])$ at exactly one endpoint
of an arc. Thus the arcs joining $\pi^{-1}(a)$ to
$\pi^{-1}(b)$ correspond precisely to the connected
components of $\mathcal C_\alpha$ that project onto
$(-\infty,0)$.

An arc with both endpoints in $\pi^{-1}(a)$ has an odd number
of folds, since $\pi$ initially increases and finally decreases.
At each fold $\det DM_p(h)$ changes sign, as it is the local
parameter $t$ in \eqref{eq:cramer}. Thus the two endpoint
contributions cancel. Each arc joining $\pi^{-1}(a)$ to
$\pi^{-1}(b)$ contributes $\pm1$ to the degree at $p=a$.
By Proposition~\ref{prop:degree}, these signs sum to $d_U$,
so there are at least $|d_U|$ such arcs.
\end{proof}

\section{Multiplicity for even measures}\label{sec:transfer}

To prove Theorem~\ref{thm:many}, we compare degrees for
measures with different supports. We therefore write
\eqref{eq:problem} as a fixed point equation in the space
$X$ of even continuous functions on $S^{n-1}$ with the
uniform norm.

\subsection{The fixed point equation}
Let $p<0$ and let $\mu\in\mathcal P_e$ have support spanning $\R^n$.
For each strictly positive $g\in X$, the measure $g^{p-1}\mu$ is
even and is not concentrated on a great subsphere. By Minkowski's
existence and uniqueness theorems~\cite{FJ}, there is a
unique origin-symmetric convex body $L$ such that
\begin{equation}\label{eq:operator}
 dS_L=g^{p-1}\,d\mu.
\end{equation}
Set $T_{p,\mu}g=h_L$. The fixed points of $T_{p,\mu}$ are precisely
the support functions of the solutions of \eqref{eq:problem}.

Fix a compact interval $I\subset(-\infty,0)$ and constants $0<c<C$.
For $p\in I$, $c\le g\le C$ and $\mu$ in a weakly compact family
of measures in $\mathcal P_e$ with spanning support, the map
$(p,\mu,g)\mapsto T_{p,\mu}g$ is continuous with
relatively compact image. Indeed, $g^{p-1}\mu$ depends continuously
on $(p,\mu,g)$ in the weak topology and lies between fixed positive
multiples of $\mu$. Hence the measures $g^{p-1}\mu$ have bounded
mass and every weak limit has support spanning $\R^n$. The assertion follows
from the continuity of the solution of the classical Minkowski
problem for origin-symmetric bodies~\cite[Proposition~3.2]{GPS}.

We shall separate solutions by their eccentricity $e(K)$.
For any solution $K$ of \eqref{eq:problem}, we have
$nV(K)=\int_{S^{n-1}}h_K^p\,d\mu$. Since $p<0$ and $\mu$ has
mass one, comparison with the inscribed and circumscribed balls gives
\begin{equation}\label{eq:ball-bounds}
 \min h_K\le (n\omega_n)^{-1/(n-p)}\le\max h_K.
\end{equation}
Put $R_0=\max\{(n\omega_n)^{1/n},(n\omega_n)^{-1/n}\}$. For
$R>R_0$ define the bounded open set
\[
 \Omega_R=\{g\in X:R^{-2}<\min g,\ \max g<R^2,\ \max g<R\min g\}.
\]
The middle term in \eqref{eq:ball-bounds} lies in $(1/R,R)$.
Thus $e(K)\le R$ implies $R^{-2}<\min h_K\le\max h_K<R^2$.
Consequently, a fixed point $h_K$ belongs to $\Omega_R$ if and
only if $e(K)<R$, and to $\partial\Omega_R$ if and only if
$e(K)=R$. Also, $\overline{\Omega_R}\subset\Omega_S$ for $S>R$.

We recall the definition of the fixed point index.
Let $\Omega\subset X$ be a bounded open set and let
$T\colon\overline\Omega\to X$ be a compact map with no fixed
point on $\partial\Omega$. The fixed point index of $T$ on
$\Omega$ is the Leray--Schauder degree
$\deg(\Id-T,\Omega,0)$~\cite{LS,Mawhin}. In finite dimensions
this is the Brouwer degree. More generally, for a compact map
on an open set with compact fixed point set, one computes the
index on any bounded open neighborhood of the fixed points
whose closure lies in the domain. The index is independent
of this choice by excision.

\Needspace{11\baselineskip}
\begin{lemma}\label{lem:ls}
Let $R>R_0$ and let $\mu\in\mathcal P_e$ have support spanning
$\R^n$. Suppose $T_{p,\mu}$ has no fixed point on $\partial\Omega_R$
for any $p\in I$. Then for all $\nu$ in a weak neighborhood of
$\mu$ and all $p\in I$, $T_{p,\nu}$ has no boundary fixed points
and has the same fixed point index on $\Omega_R$ as $T_{p,\mu}$.

If $\mu$ is given by \eqref{eq:atomic} and all solutions for
$p\in I$ have eccentricity less than $R$, then
\begin{equation}\label{eq:ls}
 \deg(\Id-T_{p,\mu},\Omega_R,0)
 =(-1)^{m-1}d_U=(-1)^{n-1}|d_U|,\qquad p\in I.
\end{equation}
\end{lemma}

\begin{proof}
	The space $\mathcal P_e$ is compact and metrizable. A measure
	$\nu\in\mathcal P_e$ has support spanning $\R^n$ if and only if
	$\int_{S^{n-1}}uu^{\mathsf T}\,d\nu(u)$ is positive definite.
	Thus the support spans $\R^n$ throughout a compact neighborhood
	of $\mu$. Suppose that $\nu_j\to\mu$, $p_j\in I$ and
	$g_j=T_{p_j,\nu_j}g_j\in\partial\Omega_R$. By the compactness
	of $I$ and the relative compactness of the images established
	above, we may assume that $p_j\to p\in I$ and
	$g_j\to g\in\partial\Omega_R$. By continuity,
	$T_{p,\mu}g=g$, a contradiction. On a smaller convex
	neighborhood of $\mu$, the equality of the indices follows
	by homotopy invariance along $(1-t)\mu+t\nu$, $0\le t\le1$.

Let $\mu$ be given by \eqref{eq:atomic} and fix $p\in I$.
We use the facet areas as coordinates. For $g\in\Omega_R$ set
$F(g)=(\alpha_i g(u_i)^{p-1})_{i=1}^m$. For $a\in\R_+^m$ let
$G(a)$ be the support function of the origin-symmetric polytope
with facet normals $\pm u_i$ and corresponding areas $a_i$,
$i\in[m]$. Thus $G(A(h))=h_{P(h)}$ for $h\in\mathcal D$.
Since $A$ is a diffeomorphism by Section~\ref{sec:normals},
$G$ is continuous.

By \eqref{eq:operator}, $T_{p,\mu}=G\circ F$ on $\Omega_R$.
Its fixed point set is compact by Lemma~\ref{lem:proper}, and
$F$ maps it onto the fixed point set of $F\circ G$ in
$G^{-1}(\Omega_R)$. Since $F(\Omega_R)$ is relatively compact
in $\R_+^m$, the two indices agree by the commutativity of the
fixed point index~\cite[Theorem~7.1, property~\textup{(VI)}]{Granas}.

For $h\in\mathcal D$ with $h_{P(h)}\in\Omega_R$, \eqref{eq:M} gives
\[
 (\Id-F\circ G)(A(h))
 =A(h)-\big(\alpha_i h_i^{p-1}\big)_{i=1}^m
 =\diag(h_i^{p-1})\big(M_p(h)-\alpha\big).
\]
By hypothesis, $h_{P(h)}\in\Omega_R$ for every solution of
\eqref{eq:M}. Thus there is a relatively compact open set $\Omega$ in
$\mathcal D$ containing all solutions of \eqref{eq:M} and satisfying
$A(\overline\Omega)\subset G^{-1}(\Omega_R)$. Then $A(\Omega)$
contains all fixed points of $F\circ G$.

The positive diagonal factor above can be deformed linearly
to the identity without changing the zeros. Hence, by
homotopy invariance,
\[
\deg((\Id-F\circ G)\circ A,\Omega,0)
=\deg(M_p,\Omega,\alpha).
\]
Since $DA=H$ has $m-1$ negative eigenvalues, excision and
the change of variables formula for the Brouwer degree give
\[
\begin{aligned}
	\deg(\Id-T_{p,\mu},\Omega_R,0)
	&=\deg(\Id-F\circ G,A(\Omega),0)\\
	&=(-1)^{m-1}\deg(M_p,\Omega,\alpha).
\end{aligned}
\]
Equations \eqref{eq:degree} and \eqref{eq:euler} give
\eqref{eq:ls}.

\end{proof}

\subsection{Affine equivalence}
We use the next lemma to rule out affine equivalence between
solutions whose eccentricities lie in separated intervals.

\Needspace{8\baselineskip}
\begin{lemma}\label{lem:classes}
	Let $R>R_0$ and $\varepsilon>0$. For every $\mu$ in some
	open dense subset of $\mathcal P_e$, any two affinely
	equivalent solutions $K,L$ for $\mu$ at exponents $p,q\in I$,
	respectively, with $e(K),e(L)\le R$, satisfy
	\begin{equation}\label{eq:pair-spaces}
		|p-q|+\|h_K-h_L\|_\infty<\varepsilon.
	\end{equation}
\end{lemma}

\begin{proof}
To prove openness, let $\mu_j\to\mu$ weakly and suppose that
each $\mu_j$ admits affinely equivalent solutions $K_j,L_j$ violating
\eqref{eq:pair-spaces} under the stated bounds. Write $L_j=B_jK_j$
with $B_j$ nonsingular. By \eqref{eq:ball-bounds}, both bodies
lie between $R^{-2}B^n$ and $R^2B^n$. Thus $B_j$ and $B_j^{-1}$
are uniformly bounded. By Blaschke's selection theorem and the
compactness of $I$, we may pass to a subsequence along which the
bodies, exponents and maps converge. The limiting map is nonsingular
and takes one limiting body onto the other. By uniform convergence
of the support functions and weak continuity of surface area
measures, the limiting bodies solve \eqref{eq:problem} for $\mu$
at the limiting exponents and still violate \eqref{eq:pair-spaces}.

For density, choose in any nonempty open subset of $\mathcal P_e$
a measure as in \eqref{eq:atomic} with $m\ge n+3$ and $U$ in
general position. This is possible since discrete measures are
dense and we may add pairs of arbitrarily small mass, perturb
the directions and normalize.

We claim that the directions can be perturbed arbitrarily
little so that no nonsingular linear map induces a nontrivial
permutation of the lines $\R u_i$.
A correspondence between two ordered families of $n+1$ lines
in general position determines a linear isomorphism up to a
nonzero scalar. Indeed, in each family write a nonzero vector
on the last line as a sum of vectors on the first $n$ lines.
These summands form a basis, unique up to a common nonzero
factor. The map taking the first basis to the second realizes
the prescribed correspondence. This construction also shows
that the map, up to a scalar, depends continuously on the two
families.

Let $\kappa$ be a nonidentity permutation of $[m]$ and choose
$i$ with $\kappa(i)\ne i$. Among the correspondences
$\R u_j\mapsto\R u_{\kappa(j)}$, only those for $j=i$ and
$j=\kappa^{-1}(i)$ involve $\R u_i$. The remaining $m-2\ge n+1$
determine the map up to a scalar, if it exists. With the other
lines fixed, $\R u_i$ must be the image of $\R u_{\kappa^{-1}(i)}$.
By the continuous dependence established above, the configurations
realizing $\kappa$ form a relatively closed set among those in
general position. Varying $\R u_i$ alone shows that this set
has empty interior. Since there are only finitely many nonidentity
permutations, the claim follows.

Perturb the masses, keeping their sum fixed, so that $\alpha$ is
not proportional to $A(\mathbf1)$. Let $K,L$ be solutions for
this measure at $p,q<0$, respectively, and suppose $L=BK$
for a nonsingular linear map $B$. The inverse transpose
$B^{-\mathsf T}$ permutes the normal lines and hence fixes
each of them. The first $n+1$ lines force $B$ to be scalar.
Thus $L=cK$ for some $c>0$. By \eqref{eq:measure} and \eqref{eq:M},
\[
 c^{n-q}h_K(u_i)^{p-q}=1\qquad (1\le i\le m).
\]
If $p\ne q$, all $h_K(u_i)$ have the same value $t$, giving
$\alpha=t^{n-p}A(\mathbf1)$, a contradiction. Thus $p=q$ and $K=L$.
\end{proof}

\subsection{Adding a pair of atoms}
Let $\mu$ be a probability measure as in \eqref{eq:atomic}.
By \eqref{eq:ls} and \eqref{eq:add}, adding two atoms of equal
mass at new antipodal points and renormalizing increases the
absolute value of the fixed point index on a domain containing
all solutions. For small added masses the index near the original
solutions is unchanged. For the insertion of normals in the
planar cone-volume problem, see Baumbach, Chen and Henk~\cite{BCH}.

\Needspace{11\baselineskip}
\begin{theorem}\label{thm:open}
Let $I\subset(-\infty,0)$ be a compact interval, $N$ a positive
integer and $L>1$. There is an open dense subset of $\mathcal P_e$
such that for each $\mu$ in this subset there are $N$ compact
connected sets $\Gamma_1,\ldots,\Gamma_N$ of solution pairs
$(p,K)$ of \eqref{eq:problem}, each projecting onto $I$, with
\begin{equation}\label{eq:separate}
 \min_{\Gamma_1}e(K)>L,\qquad
 \min_{\Gamma_{j+1}}e(K)>L\max_{\Gamma_j}e(K)\quad (1\le j<N).
\end{equation}
If $(p,K)\in\Gamma_i$ and $(q,K')\in\Gamma_j$ with $i\ne j$,
then $K$ and $K'$ are not affinely equivalent.
\end{theorem}

\begin{proof}
Fix $M\ge R_0$. We claim that for an open dense set of measures
$\mu\in\mathcal P_e$ with support spanning $\R^n$, there exist
$S>R>M$ such that for every $p\in I$ the fixed point indices of
$T_{p,\mu}$ on $\Omega_R$ and $\Omega_S$ are defined and distinct.
Openness follows from Lemma~\ref{lem:ls}.

For density, choose in any nonempty open set a discrete measure
$\nu$ as in \eqref{eq:atomic} with directions $U$. By
Lemma~\ref{lem:proper}, we can choose $R>M$ so that $\Omega_R$
contains all fixed points for $\nu$ and $p\in I$. Add atoms of
equal mass at new directions $\pm v$ and normalize to obtain a
probability measure $\mu$. By Lemma~\ref{lem:ls} we can take
the added mass so small that $\mu$ stays in the given open set
and the index on $\Omega_R$ is unchanged throughout $I$.
Applying Lemma~\ref{lem:proper} again, choose $S>R$ so that
$\Omega_S$ contains all fixed points for $\mu$ and $p\in I$. By additivity, \eqref{eq:ls} and \eqref{eq:add},
\[
 \deg(\Id-T_{p,\mu},\Omega_S\setminus\overline{\Omega_R},0)
 =(-1)^{n-1}\big(|d_{U\cup\{v\}}|-|d_U|\big)
 =(-1)^{n-1}|d_{U_v}|\ne0.
\]

Let $\mathcal U$ be a nonempty open subset of $\mathcal P_e$.
Set $\mathcal V_0=\mathcal U$. For $j=1,\ldots,N$, take
$M=\max\{L,R_0\}$ if $j=1$ and $M=LS_{j-1}$ otherwise.
By the claim, we can choose $\mu_j\in\mathcal V_{j-1}$ and
$S_j>R_j>M$ such that the fixed point indices of $T_{p,\mu_j}$
on $\Omega_{R_j}$ and $\Omega_{S_j}$ are distinct for every
$p\in I$. By Lemma~\ref{lem:ls}, both indices remain unchanged
for all $p\in I$ as $\mu$ varies in some open neighborhood
$\mathcal V_j\subset\mathcal V_{j-1}$ of $\mu_j$.

Put $\mathcal V=\mathcal V_N$. Since
$\mathcal V\subset\mathcal V_j$ for every $j$, additivity gives
\[
\deg(\Id-T_{p,\mu},\Omega_{S_j}\setminus\overline{\Omega_{R_j}},0)
\ne0
\]
for all $\mu\in\mathcal V$, $p\in I$ and $1\le j\le N$.

By \eqref{eq:ball-bounds}, every solution with $e(K)\le S_N$
satisfies $S_N^{-2}\le h_K\le S_N^2$. Since $e(K)$ is
uniformly continuous in $h_K$ under these bounds, we may
choose $\varepsilon>0$ such that
$\|h_K-h_{K'}\|_\infty<\varepsilon$ implies
$|e(K)-e(K')|<L-1$ whenever $e(K),e(K')\le S_N$.
Let $\mathcal W$ be the open dense subset of $\mathcal P_e$
given by Lemma~\ref{lem:classes} with $R=S_N$ and this
$\varepsilon$.

Fix $\mu\in\mathcal V\cap\mathcal W$. For each $j$, the map
$(p,g)\mapsto T_{p,\mu}g$ is continuous with relatively compact
image on $I\times(\overline{\Omega_{S_j}}\setminus\Omega_{R_j})$.
By the Leray--Schauder continuation theorem~\cite[Theorem~2.2]{Mawhin}
and the isometry $K\mapsto h_K$, there is a compact connected
set $\Gamma_j$ of solution pairs $(p,K)$ projecting onto $I$
with $R_j<e(K)<S_j$. For a singleton $I$, the nonzero degree
suffices. Since $R_1>L$ and $R_{j+1}>LS_j$, we obtain
\eqref{eq:separate}. Let $(p,K)\in\Gamma_i$ and $(q,K')\in\Gamma_j$ with $i<j$.
Then $e(K')>Le(K)$, so $e(K')-e(K)>L-1$.
If $K$ and $K'$ were affinely equivalent, \eqref{eq:pair-spaces}
would give $\|h_K-h_{K'}\|_\infty<\varepsilon$ and hence
$|e(K)-e(K')|<L-1$, a contradiction.

Thus the conclusion holds on $\mathcal V\cap\mathcal W$,
a nonempty open subset of $\mathcal U$ since $\mathcal W$
is open and dense. Taking the union of these intersections
over all nonempty open $\mathcal U\subset\mathcal P_e$
gives the required open dense set.

\end{proof}

\begin{proof}[Proof of Theorem~\ref{thm:many}]
In Lemma~\ref{lem:classes} and Theorem~\ref{thm:open} take
\[
 I=[-k,-1/k],\qquad R=L=k,\qquad\varepsilon=1/k,\qquad N=1
\]
for each integer $k>R_0$. By the Baire category theorem, the
intersection of the resulting open dense sets is dense in
$\mathcal P_e$.
Fix $\mu$ in this intersection. Each $p<0$ belongs to $[-k,-1/k]$
for all large $k$, so there are solutions of unbounded eccentricity
at $p$. If $K,K'$ are affinely equivalent solutions at $p,q<0$,
respectively, then for all large $k$ we have $p,q\in[-k,-1/k]$
and $e(K),e(K')\le k$. Hence \eqref{eq:pair-spaces} gives
$|p-q|+\|h_K-h_{K'}\|_\infty<1/k$. Letting $k\to\infty$ gives
$p=q$ and $K=K'$, proving part~\textup{(1)}.

By Theorem~\ref{thm:open}, it suffices for part~\textup{(2)} to
approximate each $\mu\in\mathcal P_e$ weakly by measures with
positive even polynomial densities. For $v\in S^{n-1}$ we have
\[
 c_j(1+\langle u,v\rangle^2)^j\,d\sigma(u)
 \ \longrightarrow\ \tfrac12(\delta_v+\delta_{-v})\qquad\text{weakly},
\]
where $c_j$ normalizes the mass to one. Outside any neighborhood
of $\{v,-v\}$, $1+\langle u,v\rangle^2$ is uniformly smaller
than on two sufficiently small caps about $\pm v$. Hence the
mass outside the neighborhood decays exponentially in $j$, and
evenness gives equal limiting masses at $\pm v$. Taking convex
combinations proves the assertion since discrete measures are
dense in $\mathcal P_e$.

Finally, let $d\mu=f\,d\sigma$ with $f$ a positive even polynomial
and let $h=h_K$ for any solution $K$. Since $h>0$ on the whole
sphere and $f$ is smooth and positive, Proposition~1.2 of Chou
and Wang~\cite{CW} and the remark following it give
$h\in C^\infty(S^{n-1})$. Hence $dS_K=h^{p-1}f\,d\sigma$ yields
\[
 \det(\nabla^2 h+h\,\Id)=fh^{p-1}\qquad\text{on }S^{n-1},
\]
where $\nabla^2$ denotes the covariant Hessian on the sphere.
By convexity and positivity of the right-hand side,
$\nabla^2 h+h\,\Id$ is positive definite. In analytic local
coordinates the equation is therefore elliptic and analytic near
the solution. Morrey's theorem~\cite{Morrey} gives real analyticity
of $h$.
\end{proof}

\Needspace{10\baselineskip}
\section{Central sections of boxes}\label{sec:box}

We now turn to Theorem~\ref{thm:zero}. Throughout the rest of the
paper, $\mu$ is given by \eqref{eq:atomic} with $m=n+1$ and $U$
in general position. The $u_i$ satisfy a unique linear relation
up to a scalar, with all coefficients nonzero. Changing signs of
some $u_i$ if necessary, we may write
\begin{equation}\label{eq:relation}
 \sum_{i=1}^{m}a_i u_i=0,\qquad a_i>0,\qquad \sum_{i=1}^m a_i=1.
\end{equation}
Set
\[
 \xi_i=a_i\langle x,u_i\rangle,\qquad b_i=a_i h_i,\qquad i\in[m].
\]
The map $x\mapsto\xi$ identifies $\R^n$ with the hyperplane
$\sum_i\xi_i=0$ and $P(h)$ with the section of the box
$\prod_i[-b_i,b_i]$ by this hyperplane. We
shall use the relative order of the half-lengths $b_i$
to distinguish solutions.

As $p\uparrow0$, some half-lengths may tend to zero after
normalization. We therefore consider sections in lower dimensions
as well. For $J\subset[m]$ with $|J|=d+1\ge2$ and $b_j>0$, put
\[
 \Lambda_J=\{\xi\in\R^J:\textstyle\sum_{j\in J}\xi_j=0\},
 \qquad C_J(b)=\Lambda_J\cap\prod_{j\in J}[-b_j,b_j].
\]
Write $b_J=(b_j)_{j\in J}$, or simply $b$ when the index set
is clear. For any nonempty $J$, let $F_{b_J}$ be the convolution
of the indicator functions of $[-b_j,b_j]$, $j\in J$.

For $d\ge1$, consider the section of the box by the hyperplane
$\sum_{j\in J}\xi_j=t$. Eliminating one coordinate shows that
$F_b(t)$ is the volume of the projection of this section onto
the remaining coordinates. Since $\mathbf1/\sqrt{d+1}$ is a unit normal,
we obtain
\[
 \mathcal V(b):=F_b(0)=\frac{V_d(C_J(b))}{\sqrt{d+1}},
\]
where $V_d$ denotes $d$-dimensional volume. For $J=[m]$ this gives
$V(h)=\gamma_U\mathcal V(b)$ with a constant $\gamma_U>0$.

The integral of $F_b$ from $-\infty$ to $t$ is the volume of the
part of the box where $\sum_{j\in J}\xi_j\le t$. Substituting
$\xi_j=2b_j x_j-b_j$ and differentiating the volume formula
in~\cite[Theorem~1]{MM} with respect to $t$, we obtain
\begin{equation}\label{eq:spline}
 F_b(t)=\frac1{d!}\sum_{A\subset J}(-1)^{|A|}
 \left(t+\sum_{j\in J}b_j-2\sum_{j\in A}b_j\right)_+^d,
\end{equation}
where $s_+=\max\{s,0\}$. For $d\ge2$, $C_J(b)$ has $d+1$ pairs
of facets exactly when
\begin{equation}\label{eq:triangle}
 b_j<\sum_{\ell\in J\setminus\{j\}} b_\ell\qquad(j\in J).
\end{equation}
Indeed, the inequality for $j$ means that $\xi_j=b_j$ is attained
with $|\xi_\ell|<b_\ell$ for all $\ell\ne j$. By \eqref{eq:spline},
$F_b(t)$ is $C^2$ in $(b,t)$ for $d\ge3$. For $d=2$ the same holds
near $(b,0)$ under \eqref{eq:triangle}, since none of the linear
forms in \eqref{eq:spline} vanishes there.

\subsection{The normalized equations}
For $d\ge2$ write $E(b)=(E_j(b))_{j\in J}$, where
\begin{equation}\label{eq:E}
 E_j(b)=b_j\partial_{b_j}\log\mathcal V(b).
\end{equation}
By the definition of convolution,
\[
 \mathcal V(b)=\int_{-b_j}^{b_j}F_{b_{J\setminus\{j\}}}(t)\,dt,
 \qquad \partial_{b_j}\mathcal V(b)=2F_{b_{J\setminus\{j\}}}(b_j).
\]
Thus $E_j$ is continuous even when a facet disappears. By
homogeneity, $E(cb)=E(b)$ for $c>0$ and $\sum_{j\in J}E_j(b)=d$.

For $J=[m]$, the identities $b_i=a_i h_i$ and $\partial_{h_i}V=2A_i$
give $E_i(b)=2h_i A_i(h)/V(h)$. Thus $E_i(b)/n$ is the mass
assigned to $\{\pm u_i\}$ by the cone-volume measure of $P(h)$
normalized to have mass one. Likewise, $E_j(b)/d$ is the fraction
of the volume of $C_J(b)$ in the two pyramids over the facets
in $\xi_j=\pm b_j$, taken to be zero if the facets are absent. For $d=1$,
$\mathcal V(b)=2\min_j b_j$ is not differentiable at equal half-lengths.

We now separate the shape of $P(h)$ from its size. Let $J=[m]$
and recall that $r=-p>0$. In the variables
$y_i=\log b_i$ we have $h_i=e^{y_i}/a_i$ and
$\nabla_y\log V(h)=E(b)$. Differentiating \eqref{eq:phi} gives
\[
 \partial_{y_i}\Phi_{p,\alpha}(h)
 =V(h)E_i(b)-2\alpha_i a_i^r b_i^{-r}.
\]
Write $b=\tau B$ with $\tau>0$ and normalize $B$, unless otherwise
specified, by $\max_i B_i=1$. Since $E(b)=E(B)$, the critical
point equations become
\begin{equation}\label{eq:shape}
 B_i^r E_i(B)=\lambda\beta_i,\qquad
 \beta_i=\beta_i(r)=\alpha_i a_i^r,\qquad i\in[m],
\end{equation}
where $\lambda=2/(\tau^r V(h))$. The normals enter
\eqref{eq:shape} only through the weights $\beta_i(r)$.
Conversely, for any positive solution $(B,\lambda)$ of
\eqref{eq:shape}, all pairs of facets are present since $E_i(B)>0$.
The support numbers $h_i=\tau B_i/a_i$ solve \eqref{eq:M} for
the unique scale given by
\begin{equation}\label{eq:scale}
 \tau^{n+r}=\frac{2}{\lambda\gamma_U\mathcal V(B)}.
\end{equation}

At a critical point the Hessians in $h$ and $y$ are congruent
and hence give the same Morse index. Differentiating once more
and using $2\alpha_i a_i^r b_i^{-r}=V(h)E_i(b)$ gives
\begin{equation}\label{eq:lhess}
 \frac{\nabla_y^2\Phi_{p,\alpha}(h)}{V(h)}
 =\nabla_y^2\log\mathcal V(e^y)+E(b)E(b)^{\mathsf T}
       +r\diag E(b),
\end{equation}
where $e^y=(e^{y_1},\ldots,e^{y_m})$. By homogeneity the right-hand
side is unchanged when evaluated at $y=\log B$.

\subsection{The logarithmic Minkowski problem}
We now study the cone volumes as some half-lengths tend to zero.
Let $I,J\subset[m]$ be disjoint with $|J|\ge2$ and $|I|+|J|\ge3$.
Consider a sequence of positive vectors $B=(B_i)_{i\in I\cup J}$ with
$B_i\to0$ for $i\in I$ and $B_j\to B_j^*>0$ for $j\in J$.

In the convolution integral, rescaling each interval
$[-B_i,B_i]$ with $i\in I$ to $[-1,1]$ gives
\begin{equation}\label{eq:slice}
 \frac{\mathcal V(B)}{\prod_{i\in I}B_i}
 =\int_{[-1,1]^I} F_{B_J}\Big(\sum_{i\in I}B_i x_i\Big)\,dx.
\end{equation}
If $I=\varnothing$, the right-hand side is $F_{B_J}(0)$.
By \eqref{eq:spline} the integrand converges uniformly to
$\mathcal V(B_J^*)>0$. We claim that
\begin{equation}\label{eq:thin}
 E_i(B)\to1\quad(i\in I),\qquad
 E_j(B)\to E_j(B_J^*)\quad(j\in J,\ |J|\ge3).
\end{equation}
Indeed, before rescaling in \eqref{eq:slice}, differentiation in
$B_i$ replaces the integral over $[-B_i,B_i]$ by the sum of the
endpoint values of the integrand. Hence both $\mathcal V(B)$
and $B_i\partial_{B_i}\mathcal V(B)$ are asymptotic to
$\mathcal V(B_J^*)\prod_{i\in I}(2B_i)$. For $|J|\ge3$, the
second limit follows by differentiating under the integral,
since $F_{B_J}$ is $C^1$ in all its variables by \eqref{eq:spline}.

Now let $I\cup J=[m]$ and $|J|=d+1\ge3$. Suppose that
$(B,\lambda)$ solves \eqref{eq:shape} for fixed masses as
$r\downarrow0$. For $j\in J$, we have $B_j^r\to1$ and
$\beta_j(r)\to\alpha_j$. Since $\sum_{j\in J}E_j(B)\to d$
by \eqref{eq:thin}, summing \eqref{eq:shape} over $J$ gives
$\lambda\to d/\alpha(J)$, where $\alpha(J)=\sum_{j\in J}\alpha_j$.
Thus $B_J^*$ solves the logarithmic Minkowski problem
\eqref{eq:log} below.

\Needspace{14\baselineskip}
\begin{lemma}\label{lem:log}
Let $|J|=d+1\ge3$. If $b$ satisfies \eqref{eq:triangle}, then
for $j,\ell\in J$,
\begin{equation}\label{eq:order}
 b_j>b_\ell\quad\Longleftrightarrow\quad E_j(b)<E_\ell(b).
\end{equation}
If $\max_{j\in J}\alpha_j/\min_{j\in J}\alpha_j$ is sufficiently
close to one, depending only on $d$, then
\begin{equation}\label{eq:log}
 E_j(b)=\frac{d\alpha_j}{\alpha(J)},\qquad j\in J,
\end{equation}
has a unique solution up to dilation. The solution $b$ normalized by $\prod_{j\in J}b_j=1$
is a $C^1$ function of the masses. At $y=\log b$, the
Hessian of $\log\mathcal V(e^y)$ is negative definite
on $\mathbf1^\perp$. For equal masses, $b=\mathbf1$.
\end{lemma}

\begin{proof}
Let $s=b_j$, $t=b_\ell$ with $j\ne\ell$, and put
$g=F_{b_{J\setminus\{j,\ell\}}}$. We have
$\partial_{b_j}\mathcal V=2\int_{s-t}^{s+t}g(u)\,du$ and the
analogous formula with $s$ and $t$ interchanged. Using the
evenness of $g$ and rescaling the integrals, we obtain
\begin{equation}\label{eq:pair}
 \mathcal V(b)\big(E_j(b)-E_\ell(b)\big)
 =2(s^2-t^2)\int_0^1\big[g((s+t)v)-g((s-t)v)\big]\,dv.
\end{equation}

Among the $d-1$ half-lengths defining $g$, let $L$ be the largest
and $S$ the sum of the other $d-2$. On $[0,\infty)$, $g$ is constant up to
$(L-S)_+$, strictly decreasing from there to $L+S$, and zero
beyond $L+S$. For one interval the decreasing part is empty.
For two or more intervals, proceed by induction. Let $f$ be the
convolution obtained by omitting the interval of half-length $L$. Then
\[
 g(u)=\int_{u-L}^{u+L}f(w)\,dw,\qquad
 g'(u)=f(u+L)-f(|u-L|)\quad\text{a.e.}
\]
For $0\le u\le L-S$ the integral covers the support of $f$.
For $(L-S)_+<u<L+S$, we have $|u-L|<S$.
Since none of the half-lengths defining $f$ exceeds $L$,
the induction hypothesis implies that the initial interval
on which $f$ is constant ends at or before $L$.
Thus $f(u+L)<f(|u-L|)$, and hence $g'(u)<0$ almost
everywhere in this range.

Suppose $s>t$. By \eqref{eq:triangle}, $s+t>(L-S)_+$. Thus the
average of $g$ on $[0,s+t]$ is strictly smaller than its average
on $[0,s-t]$. Equation \eqref{eq:pair} gives $E_j(b)<E_\ell(b)$.
For $s=t$ the two cone volumes are equal by symmetry. This proves
\eqref{eq:order}.

Since the right-hand sides in \eqref{eq:log} are positive, every
solution satisfies \eqref{eq:triangle}.
For equal masses, symmetry and \eqref{eq:order} give $b=\mathbf1$
as the unique solution up to dilation.

Starting at $b=\mathbf1$, vary $b_j=e^x$ and $b_\ell=e^{-x}$,
keeping the other half-lengths fixed. The derivative of
$\log\mathcal V(b)$ is $E_j(b)-E_\ell(b)$. By \eqref{eq:pair}
and dominated convergence,
\[
 \left.\frac{d^2}{dx^2}\log\mathcal V(b)\right|_{x=0}
 =\frac{8}{\mathcal V(\mathbf1)}\int_0^1\big[g(2v)-g(0)\big]\,dv<0.
\]
By permutation symmetry the Hessian of $\log\mathcal V(e^y)$
at $y=0$ is a scalar multiple of the identity on $\mathbf1^\perp$
and hence is negative definite there. This persists for $y$ near
zero by continuity. Since $E(e^y)=\nabla_y\log\mathcal V(e^y)$,
the inverse function theorem applied to $y\mapsto E(e^y)$ from
$\sum_j y_j=0$ to $\sum_j E_j=d$ gives the local existence, uniqueness
and $C^1$ dependence on the masses.

Suppose uniqueness up to dilation fails for mass ratios
arbitrarily close to one. Choose a sequence of mass vectors
with $\max_j\alpha_j/\min_j\alpha_j\to1$ and, for each,
a solution $b$ of \eqref{eq:log} not proportional to the
local solution obtained above. Normalize $b$ by $\max_j b_j=1$
and pass to a subsequence with $b\to b^*$. By
\eqref{eq:triangle}, at least two coordinates of $b^*$ are
positive. If $b_j^*=0$, then $E_j(b)\to1$ by \eqref{eq:thin},
contrary to $E_j(b)\to d/(d+1)$ by \eqref{eq:log}.
Thus $b^*$ solves \eqref{eq:log} with equal masses, so
$b^*=\mathbf1$. After rescaling to $\prod_j b_j=1$, we still
have $b\to\mathbf1$. Hence $y=\log b$ eventually lies in
the neighborhood of $0$ in $\mathbf1^\perp$ on which
$y\mapsto E(e^y)$ is injective, a contradiction.

\end{proof}

\section{The limit as \texorpdfstring{$p\uparrow0$}{p increases to zero}}\label{sec:zero}

Recall that $m=n+1$, $r=-p$ and $a_i h_i=\tau B_i$. We
classify the branches by the normalized half-lengths $B_i$
that have positive limits as $r\downarrow0$.
Choose $0<\eta_n<1/n$ so that Lemma~\ref{lem:log} applies for
$2\le d\le n$ whenever $\max_i\alpha_i\le(1+\eta_n)\min_i\alpha_i$.

\begin{proposition}\label{prop:zero}
	For each fixed $U$, there exists $r_0>0$ such that,
	for every $\alpha$ satisfying \eqref{eq:near} and every
	$p\in[-r_0,0)$, the solutions of \eqref{eq:M} are in
	one-to-one correspondence with the subsets $J$ of $[m]$
	with $|J|\ge2$.
	For each $J$, the corresponding solution $h=h(p,\alpha)$
	of \eqref{eq:M} is nondegenerate and has Morse index $|J|-1$.
	The map $(p,\alpha)\mapsto h(p,\alpha)$ is $C^1$. For fixed $\alpha$, the normalized half-lengths
	$B_i$ converge as $p\uparrow0$, with positive limits
	precisely for $i\in J$.
\end{proposition}

\begin{proof}
We first determine the possible limits of $B$. If at least three
coordinates have positive limits, we use Lemma~\ref{lem:log}
and the implicit function theorem. If only two coordinates have
positive limits, the limiting section is one-dimensional and
Lemma~\ref{lem:log} does not apply. We count the corresponding
solutions using Proposition~\ref{prop:degree}.

Scaling the masses dilates the solutions and preserves their
indices by \eqref{eq:measure} and \eqref{eq:lhess}. We work on
the compact set $\{\min_i\alpha_i=1,\ \max_i\alpha_i\le1+\eta_n\}$.
Consider any sequence of pairs $(r,\alpha)$ with
$r\downarrow0$ and $\alpha$ in this compact set. Passing
to a subsequence, we may assume that $\alpha\to\alpha^*$.
Then $\beta_i\to\alpha_i^*$.

Suppose that for each $(r,\alpha)$ in this subsequence
we are given a solution $(B,\lambda)$ of \eqref{eq:shape}.
Normalize $\max_i B_i=1$ and pass to a further subsequence
on which $B$ converges. Let $J$ consist of the indices with positive limits. By
\eqref{eq:triangle}, $|J|\ge2$. Put
\[
 I=[m]\setminus J,\qquad d=|J|-1,\qquad k=|I|=n-d,\qquad
 \rho^*=\frac{\alpha^*(J)}d.
\]
By \eqref{eq:thin}, $E_i(B)\to1$ for $i\in I$, so
$\sum_{j\in J}E_j(B)\to d$. Summing $E_j(B)=\lambda\beta_j B_j^{-r}$
over $J$ and using $B_j^r\to1$, we obtain from \eqref{eq:shape}
\begin{equation}\label{eq:limits}
 \lambda\to\frac1{\rho^*},\qquad
 E_j(B)\to\frac{\alpha_j^*}{\rho^*}\quad(j\in J),\qquad
 B_i^r\to\frac{\alpha_i^*}{\rho^*}<1\quad(i\in I).
\end{equation}
The strict inequality follows from $d(1+\eta_n)<d+1$. Thus
the $B_i$ for $i\in I$ tend to zero exponentially in $1/r$.
Replacing $B$ by $cB$ multiplies $\lambda$ by $c^r$, so
\eqref{eq:limits} is unchanged if $c$ has a positive finite limit.

\medskip
\noindent\emph{The case $d\ge2$.}
Normalize $\prod_{j\in J}B_j=1$. By \eqref{eq:thin} and
\eqref{eq:limits}, $B_J$ must converge to the unique normalized
solution $B_J^*$ of \eqref{eq:log} for $\alpha^*$ given by
Lemma~\ref{lem:log}. Write
\[
 B_i=s_i^{1/r}\quad(i\in I),\qquad B_j=e^{y_j}\quad(j\in J),
 \qquad \sum_{j\in J}y_j=0.
\]
By \eqref{eq:limits}, $s_i\to\alpha_i^*/\rho^*\in(0,1)$.
For $s_i$ near this limit, $s_i^{1/r}$ extends smoothly by
zero for $r\le0$.

Denote the integral in \eqref{eq:slice} by $W_J(B)$, so that
\(
\mathcal V(B)=\left(\prod_{i\in I}B_i\right)W_J(B).
\)
Since $B_J^*$ satisfies \eqref{eq:triangle}, it follows from
\eqref{eq:spline} that $W_J$ is positive and $C^2$ near the
limit of $B$, allowing the coordinates in $I$ to have either
sign. Thus
\[
 E_i=1+B_i\partial_{B_i}\log W_J\quad(i\in I),\qquad
 E_j=B_j\partial_{B_j}\log W_J\quad(j\in J)
\]
extend as $C^1$ functions there. The system \eqref{eq:shape}
becomes
\begin{equation}\label{eq:ift}
 s_i E_i=\lambda\beta_i\quad(i\in I),\qquad
 e^{ry_j}E_j=\lambda\beta_j\quad(j\in J).
\end{equation}
At $r=0$, we have $B_i=0$ for $i\in I$, so
$W_J(B)=2^k\mathcal V(B_J)$. Hence $E_i=1$ for $i\in I$
and $(E_j)_{j\in J}=E(B_J)$.
At $\alpha=\alpha^*$ the solution is $y=\log B_J^*$,
$\lambda=1/\rho^*$ and $s_i=\alpha_i^*/\rho^*$. The linearization
in $(s,y,\lambda)$ is invertible. Indeed, let
$(\dot s,\dot y,\dot\lambda)$ lie in its kernel. Summing over $J$
gives $\dot\lambda=0$ since $\sum_{j\in J}E_j(e^y)=d$.
As $\dot y\in\mathbf1^\perp$, Lemma~\ref{lem:log} gives $\dot y=0$.
The remaining equations give $\dot s=0$. The implicit function theorem with
parameters $(r,\alpha)$ gives a unique local solution.

To compute the Morse index, restrict the quadratic form in
\eqref{eq:lhess} to the $d$-dimensional subspace of $v\in\R^m$
given by $v_i=0$ for $i\in I$ and $\sum_{j\in J}\alpha_j^*v_j=0$.
The last two terms on the right-hand side of \eqref{eq:lhess}
tend to zero as quadratic forms on this subspace, since
$E(B)^{\mathsf T}v\to0$ by \eqref{eq:limits} and $E(B)$
remains bounded.
By the $C^2$ regularity of $W_J$, the first term on the
$J$-coordinates converges to the Hessian of
$\log\mathcal V(e^y)$ at $y=\log B_J^*$. This Hessian annihilates
$\mathbf1$ by homogeneity and is negative definite on
$\mathbf1^\perp$ by Lemma~\ref{lem:log}. Hence it is negative
definite on the indicated subspace, since the condition
$\sum_{j\in J}\alpha_j^*v_j=0$ excludes nonzero constant vectors.
If $I\ne\varnothing$, each
entry of the $I$-block of the first term in \eqref{eq:lhess} is
$O(\max_{i\in I}B_i)=o(r)$ by the chain rule, the $C^2$ regularity
of $\log W_J$ and \eqref{eq:limits}.

\medskip
\noindent\emph{The case $d=1$.}
Write $J=\{+,-\}$ and normalize $B_++B_-=2$. Put
$\delta=B_+-B_-$ and $u=\sum_{i\in I}B_i$. By \eqref{eq:triangle},
$|\delta|<u$, so $B_\pm\to1$. We exhibit a negative direction for the quadratic form in
\eqref{eq:lhess} and show that the $I$-block of the first
term on the right-hand side is again $o(r)$.

Let $X_i$, $i\in I$, be independent uniform random variables
on $[-1,1]$. Set $Y=\sum_{i\in I}B_iX_i$ and
$D=\mathbb E|Y-\delta|$. For $B_\pm$ varying independently near
one and $u$ small, \eqref{eq:slice} becomes
\begin{equation}\label{eq:overlap}
 \mathcal V(B)=2^k\Big(\prod_{i\in I}B_i\Big)(B_++B_--D).
\end{equation}
Indeed, the intervals $[-B_+,B_+]$ and $[Y-B_-,Y+B_-]$ overlap
in an interval of length $B_++B_--\max\{|Y|,|\delta|\}$.
Since $2\max\{|Y|,|\delta|\}=|Y-\delta|+|Y+\delta|$, symmetry
gives \eqref{eq:overlap}.

Let $f$ be the density of $Y$. It is even, supported on $[-u,u]$
and nonincreasing on $[0,\infty)$ by the convolution argument
in Lemma~\ref{lem:log}. Since $|\delta|<u$, it is continuous
at $\delta$ even when $k=1$. By \eqref{eq:E} and
\eqref{eq:overlap}, at $B_++B_-=2$ we have
\[
 E_+=\frac{2B_+\mathbb P\{Y>\delta\}}{2-D},\qquad
 E_-=\frac{2B_-\mathbb P\{Y<\delta\}}{2-D}.
\]
Both probabilities have positive limits by \eqref{eq:limits}.
The smaller equals $\int_{|\delta|}^u f(t)\,dt\le uf(\delta)$. Convolution with a
probability density cannot increase the supremum norm, so
for some $c>0$,
\[
 \frac{c}{u}\le f(\delta)\le\frac1{2\max_{i\in I}B_i}
 \le\frac{k}{2u}.
\]
Vary $\delta$ with $B_\pm=1\pm\delta/2$, keeping $B_I$ and $\tau$
fixed. Using $D_{\delta\delta}=2f(\delta)$ and the identity
$2\alpha_j h_j^{-r}=V(h)E_j(B)$ at the solution, we obtain
\[
 \frac1{V(h)}\frac{d^2\Phi_{p,\alpha}}{d\delta^2}
 =-\frac{2f(\delta)}{2-D}
  +(1+r)\sum_{j\in J}\frac{E_j(B)}{4B_j^2}<0
\]
for small $r$. Since $h$ is an affine function of $\delta$,
$dh/d\delta$ is a negative direction for
$\nabla^2\Phi_{p,\alpha}(h)$.

By \eqref{eq:overlap} and the $C^2$ regularity of $\mathcal V$
under \eqref{eq:triangle}, $D$ is $C^2$ near each solution.
Its first derivatives in $B_I$ are bounded in absolute value by one,
and
\[
 0\le \partial_{B_i}^2 D\le D_{\delta\delta}=O(1/u).
\]
Indeed, the symmetric second differences of $|Y-\delta|$
with step $t$ in $B_i$ and in $\delta$ are, respectively,
\[
2(|tX_i|-|Y-\delta|)_+
\quad\text{and}\quad
2(|t|-|Y-\delta|)_+.
\]
Since $|X_i|\le1$, the first is nonnegative and does not
exceed the second. Taking expectations, dividing by $t^2$
and letting $t\to0$ gives the desired inequalities. Convexity of $D$ in
$B_I$ gives the same bound in absolute value for the mixed
derivatives. Thus in logarithmic coordinates the $I$-block
of the Hessian of $\log\mathcal V$ is $O(u)=o(r)$ by
\eqref{eq:overlap} and \eqref{eq:limits}.

\medskip
\noindent\emph{The index and the number of branches.}
In both cases consider the $(k+1)$-dimensional subspace on which
the $v_j$, $j\in J$, are equal. The first term in \eqref{eq:lhess}
annihilates $\mathbf1$. Subtracting the common value from all
coordinates reduces its quadratic form to the $I$-block, which
is $o(r)$, or zero if $I=\varnothing$. All $E_i$ have positive
limits by \eqref{eq:thin} and \eqref{eq:limits}. Thus the last
term in \eqref{eq:lhess} dominates the first on this subspace,
and the middle term is nonnegative. Hence the quadratic form is positive definite on this
subspace for all sufficiently small $r>0$. Since it is
negative definite on a $d$-dimensional subspace and
$k+1+d=m$, the solution is nondegenerate of Morse index $d$.

Return to the normalization $\max_i B_i=1$. For each $J$ with
$|J|\ge3$, the candidate limits given by Lemma~\ref{lem:log}
form a compact set as the normalized masses vary. For $|J|=2$
the only candidate is the indicator vector of $J$. These compact
sets are pairwise disjoint, since each vector is positive precisely
on $J$. Choose open neighborhoods with pairwise disjoint closures,
taking balls of the same radius about the indicator vectors.

For all sufficiently small $r>0$, the normalized half-length
vector $B$ of each solution lies in the neighborhood
corresponding to some $J$, and the solution is nondegenerate
of Morse index $|J|-1$. Otherwise a
sequence of exceptions with $r\downarrow0$ would have a subsequence
with convergent masses and normalized half-lengths, contradicting
the limit and index computations above.

Each neighborhood with $|J|\ge3$ contains exactly one normalized
solution for all sufficiently small $r>0$. Indeed, consider any
sequence with $r\downarrow0$ and $\alpha\to\alpha^*$. For the
limiting masses, Lemma~\ref{lem:log} gives $B_J^*$. The implicit
function theorem applied to \eqref{eq:ift} at $r=0$ gives a
solution for all sufficiently large terms of the sequence.
After normalization by $\max_i B_i=1$ it lies in the prescribed
neighborhood. Suppose that along a subsequence this neighborhood contains
two distinct solutions. Normalize both by $\prod_{j\in J}B_j=1$.
By \eqref{eq:limits} and Lemma~\ref{lem:log}, both then converge
in $(s,y,\lambda)$ to the solution of \eqref{eq:ift} at
$(r,\alpha)=(0,\alpha^*)$, contradicting local uniqueness. Equation~\eqref{eq:scale}
determines the scale. Compactness of the normalized mass range
gives the assertion uniformly in the masses.

For fixed $r$ and $\alpha$ the solution set is now compact by
Lemma~\ref{lem:proper} and discrete by nondegeneracy, hence finite.
By \eqref{eq:gp} the total degree is $-n$. The solutions with
$|J|\ge3$ contribute
\[
 \sum_{j=3}^m(-1)^{j-1}\binom mj=\binom m2-n.
\]
Every remaining solution has index one and contributes $-1$.
Hence there are exactly $\binom m2$ such solutions.

To locate these solutions, decrease $r_0$ if necessary so that
$(\max_i a_i/\min_i a_i)^{r_0}<1+\eta_n$. For $0<r\le r_0$ the masses
$\alpha_i=a_i^{-r}$ satisfy \eqref{eq:near} and all weights
$\beta_i$ coincide. Coordinate permutations preserve \eqref{eq:shape} and act
transitively on the $\binom m2$ balls. Hence all these balls
contain the same number of normalized solutions. Since
\eqref{eq:scale} determines the scale uniquely, the preceding
count shows that this number is one. As the masses vary in \eqref{eq:near}, the number in
each ball is locally constant by Lemma~\ref{lem:proper} and
nondegeneracy, since there are no solutions on its boundary.
The range \eqref{eq:near} is convex, so the count is constant.
Finally, \eqref{eq:linearization} and the implicit
function theorem give the asserted $C^1$ dependence on $(p,\alpha)$.
\end{proof}

Fix masses satisfying \eqref{eq:near}. For $p<0$ sufficiently close
to zero there are $\binom{n+1}{d+1}$ solutions of index $d$ for
$1\le d\le n$, and $2^{n+1}-n-2$ solutions in all. Together with
Theorem~\ref{thm:far}\textup{(1)}, this proves both counts in
Theorem~\ref{thm:zero}\textup{(1)}.

Only the branch $J=[m]$ stays bounded as $p\uparrow0$.
Indeed, on every other branch $\mathcal V(B)\to0$ by
\eqref{eq:slice}, while $\lambda$ has a positive limit by
\eqref{eq:limits}. Thus $\tau\to\infty$ by \eqref{eq:scale}
and $h_j\to\infty$ for $j\in J$. On the branch $J=[m]$,
$\tau$ has a positive finite limit and \eqref{eq:M} gives
$S_0(K,\cdot)=\mu$ for the limiting polytope $K$. This solution
is unique among origin-symmetric convex bodies. Indeed, any
such solution is a polytope with the prescribed facet normals,
and $h_iA_i(h)=\alpha_i$ fixes its volume at $2\alpha([m])/n$.
Its half-lengths satisfy \eqref{eq:log}, so uniqueness follows
from Lemma~\ref{lem:log}.

\Needspace{10\baselineskip}
\section{Bifurcation}\label{sec:folds}

Recall that $m=n+1$, $U$ is in general position and $r=-p$.
We first compare the Morse indices at the two ends of the
parameter interval.

\begin{proof}[Proof of the fold bound in Theorem~\ref{thm:zero}]
Fix masses satisfying \eqref{eq:near} for which
Proposition~\ref{prop:generic} holds. By Lemma~\ref{lem:proper} and the implicit function theorem,
the number of solutions of each Morse index is finite and
constant on every interval of regular values of the projection
onto the $p$-axis. At each fold two solutions appear
or disappear. Folds at the same exponent are counted separately.

As $p$ increases from $-\infty$ to zero, the net gain in pairs of
solutions is
\[
 \frac{(2^{n+1}-n-2)-(n+2)}2=2^n-n-2.
\]
By Propositions~\ref{prop:far} and~\ref{prop:zero}, there is
exactly one solution of index zero near $-\infty$ and none
near zero. Thus at least one pair disappears. The total number of folds
is therefore at least $(2^n-n-2)+2=2^n-n$.
\end{proof}

\subsection{Noncompact components for nearly equal masses}
Recall the definition of $\mathcal C_\alpha$ in \eqref{eq:curve}.
For fixed $U$, choose $0<r_0<1<r_1$ so that all solutions for
$0<r\le r_0$ and $r\ge r_1$ lie on the nondegenerate branches in
Propositions~\ref{prop:zero} and~\ref{prop:far}, respectively.
The same $r_0,r_1$ work for all masses satisfying \eqref{eq:near},
since by \eqref{eq:measure} we may normalize the masses to lie in
the compact set $\{\min_i\alpha_i=1,\ \max_i\alpha_i\le1+\eta_n\}$.

We label the $2^m$ branches at the two ends of $(-\infty,0)$ by
the subsets $J$ of $[m]$. For $|J|\le1$ the branch labeled by
$J$ converges to $Q_{[m]\setminus J}$ as $p\to-\infty$ by
Proposition~\ref{prop:far}. Thus $J$ records the pairs of facets
that disappear. For $|J|\ge2$, $J$ records the half-lengths
with positive limits after normalization as $p\uparrow0$, as in
Proposition~\ref{prop:zero}.

To determine which branches lie in the same component, we compare
the half-lengths $b_i=a_i h_i$. Dividing two equations in
\eqref{eq:shape} gives
\begin{equation}\label{eq:ratio}
 \left(\frac{b_i}{b_j}\right)^r
 =\frac{\beta_i(r)}{\beta_j(r)}\,\frac{E_j(b)}{E_i(b)},
 \qquad \beta_i(r)=\alpha_i a_i^r.
\end{equation}
If $b_i=b_j$, then $E_i(b)=E_j(b)$ by symmetry, so
$\beta_i(r)=\beta_j(r)$. Thus $b_i-b_j$ has constant sign on any connected subset
of $\mathcal C_\alpha$ on which $\beta_i(r)\ne\beta_j(r)$.

Let $T(r)$ be the set of indices at which $\beta_i(r)$ is largest.
For large $r$ this set is constant. Denote its eventual value by $T$.
Thus $T$ consists of the indices with largest $\alpha_i$ among
those with largest $a_i$.

\begin{theorem}\label{thm:pairing}
For fixed $U$ there exists $0<\delta_U\le\eta_n$ such that if
$\max_i\alpha_i<(1+\delta_U)\min_i\alpha_i$, then the branches
labeled by $J$ and $J'$ lie in the same connected component of
$\mathcal C_\alpha$ if and only if
\[
 J\setminus T=J'\setminus T.
\]
Thus $\mathcal C_\alpha$ has $2^{m-|T|}$ noncompact connected
components, each containing $2^{|T|}$ of these branches.
Exactly $n-\max\{|T|-2,0\}$ components project onto $(-\infty,0)$.
\end{theorem}

\begin{proof}
Choose $0<\delta_U\le\eta_n$ so small that
$(1+\delta_U)a_i^{r_0}<a_j^{r_0}$ whenever $a_i<a_j$.
Then $T(r)=T$ for $r\ge r_0$.

By Lemma~\ref{lem:proper}, the part of $\mathcal C_\alpha$
with $r_0\le r\le r_1$ is compact. The branches over
$(0,r_0]$ and $[r_1,\infty)$ are disjoint graphs, each
meeting this compact part at a single endpoint. Sending
each branch to its endpoint and fixing the compact part
gives a continuous retraction onto the latter. Thus two
branches lie in the same connected component of
$\mathcal C_\alpha$ if and only if their endpoints lie
in the same connected component of the compact part.

Fix $j\in T$. By \eqref{eq:ratio}, $b_i\ne b_j$ for $i\notin T$
and $r\ge r_0$. Thus
\[
 S=\{i\notin T:b_i>b_j\}
\]
is constant on each connected component of the compact part.
We claim that at the endpoint labeled by $J$,
\begin{equation}\label{eq:label}
 S=J\setminus T.
\end{equation}

At $r_1$ we have $|J|\le1$. Fix $i\notin T$. Since $b_i$ and
$b_j$ cannot cross, we may compare them as $r\to\infty$.
If $J=\{k\}$, then $b_\ell\to a_\ell$ for $\ell\ne k$ and
$b_k\to\sum_{\ell\ne k}a_\ell$. Indeed, on $Q_{[m]\setminus\{k\}}$
the coordinates $\xi_\ell$, $\ell\ne k$, vary independently in
$[-a_\ell,a_\ell]$ and $\xi_k=-\sum_{\ell\ne k}\xi_\ell$.
Thus the disappearing pair has the largest limiting half-length.

Suppose the $i$th and $j$th pairs both remain. If $a_i<a_j$,
then $b_i<b_j$ for large $r$. If $a_i=a_j$, then $\alpha_i<\alpha_j$ and $E_i,E_j$
have the same positive limit by symmetry. Hence \eqref{eq:ratio}
gives $(b_i/b_j)^r\to\alpha_i/\alpha_j<1$.
This proves \eqref{eq:label} at $r_1$.

At $r_0$ we have $|J|\ge2$. To compare $b_i$ with $b_j$ for
$i\notin T$, increase $\alpha_j$ to a value strictly between
$\max_i\alpha_i$ and $(1+\delta_U)\min_i\alpha_i$, keeping the
other masses fixed. Throughout this change
$\beta_i(r_0)<\beta_j(r_0)$. The endpoint labeled by $J$ varies
continuously by Proposition~\ref{prop:zero}, so $b_i-b_j$ keeps
its sign by \eqref{eq:ratio}.

For the modified masses $\alpha'$, the weight
$\alpha'_j a_j^r$ is strictly largest for every $r>0$. Hence
we can compare the half-lengths on this branch as $r\downarrow0$.
If $j\notin J$, then for $i\notin J\cup\{j\}$,
\[
 (B_i/B_j)^r\longrightarrow\alpha'_i/\alpha'_j<1
\]
by \eqref{eq:limits}, while the $B_i$ with $i\in J$ have positive
limits. If $j\in J$, then for $i\in J\setminus\{j\}$ we have
$E_i/E_j\to\alpha'_i/\alpha'_j<1$ by \eqref{eq:limits}, so
$b_i>b_j$ by \eqref{eq:order} applied to $b$ for small $r>0$.
The remaining $B_i$ tend to zero. Thus, for each $i\notin T$,
we have $b_i>b_j$ at $r=r_0$ if and only if $i\in J$.
By the preceding paragraph, this remains true for the
original masses. This proves \eqref{eq:label} at $r_0$
and hence necessity.

For the converse, first suppose that $\alpha$ is generic as in
Proposition~\ref{prop:generic} and $T=\{j\}$. The compact part is
a one-dimensional manifold with boundary, since $r_0,r_1$ are
regular values. Each component with boundary is an arc.
For each $S\subset[m]\setminus\{j\}$, exactly two labels give
this set in \eqref{eq:label}, namely $S$ and $S\cup\{j\}$.
Since $S$ is constant on each arc, the two points with
these labels must be the endpoints of the same arc.

Now fix arbitrary masses in the stated range and $j\in T$.
By increasing $\alpha_j$ slightly and using the density in
Proposition~\ref{prop:generic}, we can approximate these masses
by generic ones for which $T=\{j\}$. Fix $J$ with $j\notin J$. For each approximating mass vector,
the preceding argument gives an arc joining the endpoints
labeled by $J$ and $J\cup\{j\}$ in the compact part of the
corresponding solution set. By Lemma~\ref{lem:proper}, all
these arcs lie in a common compact set.
The family of nonempty compact subsets of this set is compact
in the Hausdorff metric. Hence a subsequence of the arcs converges
to a nonempty compact connected set. By continuity of $(p,h)\mapsto M_p(h)$,
this set lies in $\mathcal C_\alpha$. It contains
the two prescribed endpoints by the continuous dependence in
Propositions~\ref{prop:far} and~\ref{prop:zero}. Thus adding or
removing any $j\in T$ preserves the component, proving sufficiency.

Every component containing none of the labeled branches is
closed in the part over $[r_0,r_1]$ and hence compact. There are
$2^{m-|T|}$ choices for $S=J\setminus T$ and $2^{|T|}$ labels
for each choice. The component indexed by $S$ projects onto $(-\infty,0)$
precisely when it contains branches at both ends, that is,
when $|S|\le1<|S|+|T|$. This holds for each singleton,
and also for the empty set if $|T|\ge2$. Hence exactly
$n-\max\{|T|-2,0\}$ components project onto $(-\infty,0)$.
\end{proof}

Distinct masses give $|T|=1$, proving part~\textup{(2)} of
Theorem~\ref{thm:zero}. Thus the lower bound in
part~\textup{(2)} of Theorem~\ref{thm:far} is sharp for $m=n+1$.

\Needspace{9\baselineskip}
\subsection{Three pairs of normals in the plane}\label{sec:plane}
We now show that the fold bound in Theorem~\ref{thm:zero} is
sharp in the plane. Stancu~\cite{StancuCount} studied the number of
solutions to the discrete planar logarithmic Minkowski problem.
For three antipodal pairs in the plane there is at most one
origin-symmetric solution at $p=0$~\cite[Theorem~5.2]{BL}.
For the planar $L_p$ Minkowski equation with a positive weight,
Cheng, Xia and Yuan~\cite{CXY} observed a saddle-node bifurcation
numerically.

When $n=2$, Minkowski's existence theorem and
\eqref{eq:relation} give a triangle of perimeter one with
outer unit normals $u_1,u_2,u_3$ and corresponding side
lengths $a_1,a_2,a_3$.
Recall that $T$ is the set of indices at which $\alpha_i a_i^r$
is maximal for all sufficiently large $r$.

\Needspace{16\baselineskip}
\begin{theorem}\label{thm:plane-folds}
Let $n=2$ and $m=3$. For all positive masses,
$2\le N_\mu(p)\le4$ whenever $p<0$ and $p\ne-1$, while
\[
N_\mu(-1)=
\begin{cases}
	1 & \text{if }\alpha_1a_1=\alpha_2a_2=\alpha_3a_3,\\
	2 & \text{otherwise}.
\end{cases}
\]

For fixed $U$, if $|T|=1$ and $\max_i\alpha_i/\min_i\alpha_i$
is sufficiently close to one, the solution set has exactly four
connected components, all noncompact. There are exactly two
singular solutions, both folds, at exponents $p_-<-1<p_+<0$, and
\[
 N_\mu(p)=
 \begin{cases}
 4 & \text{if }p<p_-\text{ or }p_+<p<0,\\
 3 & \text{if }p=p_-\text{ or }p=p_+,\\
 2 & \text{if }p_-<p<p_+.
 \end{cases}
\]
\end{theorem}

\begin{proof}
By \eqref{eq:gp}, $M_p$ has degree $-2$. To bound the number of
solutions, we first show that at most one has $\det DM_p(h)\ge0$.

Put $2s=\sum_i a_i h_i$ and
$x_i=1-a_i h_i/s$. By \eqref{eq:triangle}, $h\in\mathcal D$
corresponds to $s>0$ and a point $x$ in the open triangle
$x_i>0$, $\sum_i x_i=1$. By \eqref{eq:spline},
$\partial_{b_i}\mathcal V=2(\sum_j b_j-2b_i)$, so
$A_i(h)=2\gamma_U a_i s x_i$. Hence
\[
 M_{p,i}(h)=2\gamma_U s^{2+r}a_i^{-r}x_i(1-x_i)^{1+r}.
\]
Let $\Pi$ denote orthogonal projection onto $\mathbf1^\perp$.
Taking logarithms in $M_p(h)=\alpha$ and applying $\Pi$
eliminates $s$ and gives
\begin{equation}\label{eq:triangle-map}
 F(r,x):=\Pi\left(\log\frac{x_i(1-x_i)^{1+r}}{\beta_i(r)}\right)_{i=1}^3
 =0,\qquad \beta_i(r)=\alpha_i a_i^r.
\end{equation}
The common value of the three ratios is $(2\gamma_U s^{2+r})^{-1}$,
so $x$ determines $s$ uniquely.

Put $g=\det D_xF(r,x)$, with the determinant taken on
$\mathbf1^\perp$. Then $g$ and $\det DM_p(h)$ have the same sign.
Indeed, use the mean and the orthogonal projection onto
$\mathbf1^\perp$ as coordinates in $\R^3$. With respect to
$(\log s,x)$, the derivatives of $\log M_p(h)$ and $\log h$
are block triangular with respective diagonal blocks
\[
 2+r,\quad D_xF(r,x)\qquad\text{and}\qquad
 1,\quad -\Pi\diag\big((1-x_i)^{-1}\big)\big|_{\mathbf1^\perp}.
\]
The last block is negative definite on the two-dimensional
space $\mathbf1^\perp$ and hence has positive determinant.
Taking the ratio of the two Jacobian determinants gives
$\sgn\det D_{\log h}\log M_p(h)=\sgn g$.
Since the componentwise logarithm preserves orientation,
the claim follows.

For $v\in\mathbf1^\perp$, $D_xF(r,x)v=\Pi(d_i v_i)_{i=1}^3$, where
$d_i=(1-(2+r)x_i)/(x_i(1-x_i))$. Thus $D_xF(r,x)$ is symmetric.
Computing its determinant in the basis $(1,0,-1),(0,1,-1)$ gives
\begin{equation}\label{eq:plane-det}
 3g=\sum_{i<j}d_i d_j,\qquad
 3g\prod_i(1-x_i)=2(r-1)^2-r\Big(\sum_i\frac1{x_i}-9\Big),
\end{equation}
where we used $1-x_k=x_i+x_j$ for distinct $i,j,k$ in the
second identity.

For $r=1$, $g<0$ except at the center $\mathbf1/3$, where $g=0$.
If the weights $\beta_i(1)$ are not all equal, the center does
not solve \eqref{eq:triangle-map}. Every solution then contributes
$-1$ to the degree, so there are exactly two. If the weights are
equal, the three values $x_i(1-x_i)^2$ coincide.
Since $t(1-t)^2$ first increases and
then decreases on $(0,1)$, two coordinates agree. Writing them
as $t,t$ gives $t(1-t)^2=(1-2t)(2t)^2$, so $(1-3t)^2=0$.
Thus the center is the only solution.

Now suppose $r\ne1$. Let $D_r$ be the set in the open triangle
where $g\ge0$. By \eqref{eq:plane-det} and the strict convexity
of $\sum_i1/x_i$, $D_r$ is a compact strictly convex set with the
center in its interior. At the center, $D_xF(r,\mathbf1/3)=\frac32(1-r)\Id$ on
$\mathbf1^\perp$. Since the interior of $D_r$ is connected
and $g>0$ there, both eigenvalues of $D_xF$ retain the sign
of $1-r$ throughout the interior. For distinct $x,y\in D_r$
the open segment joining them lies in the interior of $D_r$.
Integrating along this segment shows that
$\langle F(r,y)-F(r,x),y-x\rangle$ has sign $\sgn(1-r)$.
Hence $F(r,\cdot)$ is injective on $D_r$, so at most one
solution has $g\ge0$.

At a regular value of $M_p$, the degree $-2$ gives at most
three solutions with $g<0$. This bound also holds at a critical
value. Indeed, four such solutions would persist at nearby
regular values by the inverse function theorem and Sard's
theorem. Thus $N_\mu(p)\le4$.

For $r\ne1$, the operator $D_xF$ cannot vanish. Indeed, evaluating
its quadratic form on the differences of the standard basis
vectors would then give $d_i+d_j=0$ for all $i\ne j$. Hence
all $d_i$ would vanish, forcing $x_i=1/(2+r)$ for all $i$ and
thus $r=1$. By the block decomposition above,
$\operatorname{rank} DM_p(h)\ge2$.

If $h$ were the only solution, its local degree would be $-2$.
By the inverse function theorem, in local coordinates centered
at $h$ and $\alpha$, the map $M_p$ takes the form
$(y,t)\mapsto(y,\varphi(y,t))$, with $y\in\R^2$ and $t\in\R$.
On a small product neighborhood of the origin, the homotopy
$(y,t)\mapsto(y,\varphi(\theta y,t))$, $0\le\theta\le1$,
leaves the zero set unchanged. By the product formula, the
absolute value of the local degree is therefore that of
$t\mapsto\varphi(0,t)$, which is at most one. Since the nonzero degree guarantees existence, we conclude
that $N_\mu(p)\ge2$ for $p<0$ with $p\ne-1$.

Now fix $U$, assume $|T|=1$ and take the mass ratios sufficiently
close to one.
As in the proof of Theorem~\ref{thm:pairing}, $T(r)=T$ on
$[r_0,r_1]$. Hence at $r=1$ there are two solutions, both
nondegenerate. At every singular solution we have $r_0<r<r_1$
and $r\ne1$. If one $d_i$
vanished, two would vanish by \eqref{eq:plane-det}. Then two
coordinates would equal $1/(2+r)$, the maximizer of
$t(1-t)^{1+r}$, contradicting $|T(r)|=1$ by \eqref{eq:triangle-map}.

At a singular solution, the vector
$v$ with entries $v_i=1/d_i$ satisfies $\sum_i v_i=0$ by
\eqref{eq:plane-det} and spans the kernel of $D_xF$. The nonzero
eigenvalue $\lambda$ has sign $\sgn(1-r)$ by continuity from the
interior of $D_r$. Differentiating \eqref{eq:plane-det} in the direction $v$
and using $g=0$ and $\sum_i v_i=0$, we obtain
\[
 3D_xg[v]\prod_i(1-x_i)
 =r\sum_i v_i\big(x_i^{-2}-(2+r)^2\big)>0,
\]
since $v_i$ has the sign of $1/(2+r)-x_i$.

We have $\partial_r F=\Pi\ell$, where $\ell_i=\log((1-x_i)/a_i)$.
We claim that if the mass ratios are sufficiently close to one,
then at every singular solution
\[
 x_i<x_j\quad\Longrightarrow\quad\ell_i>\ell_j.
\]
For $a_i=a_j$ this follows from the definition of $\ell_i$.
For $a_i\ne a_j$, suppose to the contrary that there is
a sequence of singular solutions with mass ratios tending
to one such that $x_i<x_j$ and $\ell_i\le\ell_j$. Then
\eqref{eq:triangle-map} gives
\[
 \log\frac{\alpha_j}{\alpha_i}
 =\log\frac{x_j(1-x_j)}{x_i(1-x_i)}+r(\ell_j-\ell_i).
\]
Both terms are nonnegative, since
$x_j(1-x_j)-x_i(1-x_i)=(x_j-x_i)x_k$ for $k\ne i,j$.
Since $\alpha_j/\alpha_i\to1$, both terms tend to zero. By \eqref{eq:plane-det} and $r_0\le r\le r_1$,
$x$ stays in a compact subset of the open triangle. At a limit
we would have $x_i=x_j$ and $\ell_i=\ell_j$, contrary to
$a_i\ne a_j$.

Thus every $\ell_i$ with $v_i>0$ exceeds every $\ell_j$ with
$v_j<0$. Since $\sum_i v_i=0$, we obtain $v\cdot\ell>0$.
In an orthonormal eigenbasis of $D_xF$ with first vector $v/|v|$,
expansion along the first row gives
\[
 \det D_{(r,x)}(F,g)
 =-\lambda\,\frac{(v\cdot\ell)D_xg[v]}{|v|^2}.
\]
This determinant has sign $\sgn(r-1)$. As in \eqref{eq:cramer},
$t=g$ is a local parameter and $dr/dt=t/\det D_{(r,x)}(F,g)$.
Thus $r$ has a nondegenerate minimum if $r>1$ and a nondegenerate
maximum if $r<1$. Since $s$ depends smoothly on $(r,x)$,
these are folds of $\mathcal C_\alpha$.

Since $D_{(r,x)}(F,g)$ is invertible at every zero of $(F,g)$,
the singular solutions form a discrete set. This set is closed
in the compact part of $\mathcal C_\alpha$ over $[r_0,r_1]$,
so it is finite. By Lemma~\ref{lem:proper} and the implicit
function theorem, the count is constant between successive
critical values. As $r$ moves away from one in either direction,
each fold increases the count by two. There are two solutions
at $r=1$ and, by Theorem~\ref{thm:zero}\textup{(1)}, four near
either end.
Hence there is exactly one fold on each side, with three solutions
at each fold. Returning to $p=-r$ gives the stated counts.

\Needspace{6\baselineskip}
By Theorem~\ref{thm:pairing}, there are four noncompact components.
On a compact component $r$ would attain both a minimum and a
maximum, necessarily at folds. The minimum would exceed one
and the maximum would be less than one, which is impossible.
\end{proof}

\Needspace{6\baselineskip}
Already in the plane, the constant $\delta_U$ in
Theorem~\ref{thm:zero}\textup{(2)} cannot be chosen independently
of $U$. Indeed, take the outer
unit normals of a triangle with side lengths
$(a_1,a_2,a_3)=\tfrac13(1-\varepsilon,1,1+\varepsilon)$,
where $0<\varepsilon<1/2$,
and put $\alpha_i=1/a_i$. The masses are distinct and
$\max_i\alpha_i/\min_i\alpha_i=(1+\varepsilon)/(1-\varepsilon)\to1$
as $\varepsilon\downarrow0$, yet $N_\mu(-1)=1$ by
Theorem~\ref{thm:plane-folds}. Thus at most one component
projects onto the whole interval $(-\infty,0)$.

\bigskip
\section*{Use of generative AI}

During the preparation of this work, the authors used
ChatGPT (OpenAI, GPT-6, GPT-6.1, GPT-6.2 and GPT-6.3)
to help develop and check parts of the proofs,
including the calculation of Morse indices for $p$ close to
zero and the analysis of the number of solutions and fold
points for three pairs of antipodal normals in the plane.
The authors directed this work, reviewed and revised the
arguments as needed, and take full responsibility for the
content of this article.

\Needspace{8\baselineskip}

\end{document}